\documentclass[11pt,a4paper]{amsart}
\newcommand{\Title}{Jordan Reconstruction from Lattices of Affiliated Subspaces}%
\newcommand{\ShortTitle}{Jordan reconstruction from affiliated subspaces}%

\newcommand{\AuthorOne}{Indrajit Ghosh}%
\newcommand{\AuthorOneAddr}{%
	Department of Mathematics, Indian Institute of Technology Kanpur, Uttar Pradesh 208 016, India
}%

\newcommand{\AuthorOneEmail}{%
	indrajitghosh912@gmail.com, indrajitg@iitk.ac.in
}%

\newcommand{\SubjectClassText}{Primary 46L10; Secondary 06B15, 06C05, 47A05}

\newcommand{\Keywords}{von Neumann algebra, affiliated subspace, operator range, modular lattice, Jordan $*$-isomorphism, lattice realizability}

\newcommand{\pdfTitle}{\Title}
\newcommand{\pdfAuthor}{Indrajit Ghosh}
\newcommand{\pdfSubject}{Mathematics, Research paper}
\newcommand{\pdfKeywords}{\Keywords}
\newcommand{\pdfCreator}{TeXlive}
\newcommand{\pdfCreationDate}{\today}
\newcommand{\pdfColorLink}{true}
\newcommand{\pdfLinkColor}{cyan}
\newcommand{\pdfUrlColor}{blue}
\newcommand{\pdfCiteColor}{magenta}

\usepackage[top=0.9in, bottom=1in, left=0.7in, right=0.7in]{geometry}
\usepackage{amsmath, amssymb, amsthm} 
\usepackage[utf8]{inputenc}
\usepackage[T1]{fontenc}
\usepackage{mathtools}
\usepackage{mathrsfs} 
\usepackage{xfrac} 
\usepackage{dsfont} 
\usepackage{array}
\usepackage{verbatim}
\usepackage{graphicx}
\usepackage{mdframed}
\usepackage{enumitem} 
\usepackage{hyperref}
\hypersetup{
	pdftitle={\pdfTitle},
	pdfauthor={\pdfAuthor},
	pdfsubject={\pdfSubject},
	pdfcreationdate={\pdfCreationDate},
	pdfcreator={\pdfCreator},
	pdfkeywords={\pdfKeywords},
	colorlinks=\pdfColorLink,
	linkcolor={\pdfLinkColor},
	urlcolor=\pdfUrlColor,
	citecolor=\pdfCiteColor,
	pdfpagemode=UseOutlines,
}
\usepackage{tikz-cd} 
\usepackage{lipsum}
\usetikzlibrary{matrix,arrows}
\usepackage[english]{babel}
\usepackage{lmodern}
\usepackage{bbm} 
\usepackage[dvipsnames]{xcolor}
\usepackage[most]{tcolorbox}
\usepackage{xparse}

\theoremstyle{plain}
\newtheorem{theorem}{Theorem}[section]
\newtheorem{proposition}[theorem]{Proposition}
\newtheorem{lemma}[theorem]{Lemma}
\newtheorem{corollary}[theorem]{Corollary}

\theoremstyle{definition}
\newtheorem{definition}[theorem]{Definition}
\newtheorem{example}[theorem]{Example}

\newtheorem*{maintheoremA}{Theorem A}
\newtheorem*{maintheoremB}{Theorem B}
\newtheorem*{maintheoremC}{Theorem C}

\theoremstyle{remark}
\newtheorem{remark}[theorem]{Remark}

\numberwithin{equation}{section}

\newtheoremstyle{ser}
{8pt}
{8pt}
{\it}
{}
{\sf}
{:}
{6mm}
{}

\theoremstyle{ser}

\newtheoremstyle{serr}
{8pt}
{8pt}
{\normalfont}
{}
{\sf}
{.}
{6mm}
{}

\theoremstyle{serr}

\theoremstyle{ser}

\theoremstyle{ser}

\newtheoremstyle{collabquestion}
  {8pt}
  {8pt}
  {\normalfont}
  {}
  {\sffamily\bfseries\color{blue!70!black}}
  {.}
  {.5em}
  {}

\theoremstyle{collabquestion}
\newtheorem{qninner}{Question}

\definecolor{indraRed}{rgb}{0.593, 0.183, 0.183}
\definecolor{indraPink}{rgb}{0.858, 0.188, 0.478}
\definecolor{indraBlue}{rgb}{0, 0.199, 0.398}
\definecolor{madridBlue}{rgb}{0.199, 0.199, 0.695}
\definecolor{metropolisThemeColor}{rgb}{0.105, 0.214, 0.234}
\definecolor{metropolisBarColor}{rgb}{0.984, 0.0.515, 0.015}
\definecolor{UBCblue}{rgb}{0.04706, 0.13725, 0.26667} 
\definecolor{UBCgrey}{rgb}{0.3686, 0.5255, 0.6235} 

\makeatletter
\def\mathcolor#1#{\@mathcolor{#1}}
\def\@mathcolor#1#2#3{%
	\protect\leavevmode
	\begingroup
	\color#1{#2}#3%
	\endgroup
}
\makeatother

\makeatletter
\def\ps@headings{\ps@empty
  \def\@evenhead{\normalfont\scriptsize\hfil \leftmark{}{}\hfil}%
  \def\@oddhead{\normalfont\scriptsize\hfil \rightmark{}{}\hfil}%
  \let\@mkboth\markboth
  \def\@evenfoot{\normalfont\scriptsize\hfil\thepage\hfil}%
  \def\@oddfoot{\normalfont\scriptsize\hfil\thepage\hfil}%
}
\makeatother

\makeatletter
\def\author@andify{%
  \nxandlist {\unskip ,\penalty-1 \space\ignorespaces}%
    {\unskip {} \@@and~}%
    {\unskip \penalty-2 \space \@@and~}%
}
\makeatother

\definecolor{indraRed}{rgb}{0.593, 0.183, 0.183}
\definecolor{indraPink}{rgb}{0.858, 0.188, 0.478}
\definecolor{indraBlue}{rgb}{0, 0.199, 0.398}
\definecolor{madridBlue}{rgb}{0.199, 0.199, 0.695}
\definecolor{metropolisThemeColor}{rgb}{0.105, 0.214, 0.234}
\definecolor{metropolisBarColor}{rgb}{0.984, 0.0.515, 0.015}
\definecolor{UBCblue}{rgb}{0.04706, 0.13725, 0.26667} 
\definecolor{UBCgrey}{rgb}{0.3686, 0.5255, 0.6235} 

\newcommand{\nul}{\textnormal{\textrm{null}}}
\newcommand{\dom}{\textnormal{\textrm{dom}}}
\newcommand{\ran}{{\rm ran}}

\newcommand{\C}{\mathbb{C}}

\newcommand{\N}{\mathbb{N}}

\NewDocumentCommand{\mn}{m O{\mathbb{C}}}
{\mathbb{M}_{#1}(#2)} 

\DeclareMathOperator{\Comp}{Comp}
\DeclareMathOperator{\Sub}{Sub}
\DeclareMathOperator{\Inc}{Inc}
\DeclareMathOperator{\Stone}{Stone}
\DeclareMathOperator{\PrId}{PrId}
\newcommand{\Aff}{\operatorname{Aff}_{s}}
\newcommand{\PP}[1]{#1_{\mathrm{proj}}}

\newcommand{\jiso}{\cong_{\mathrm{Jordan}*}}
\newcommand{\scdom}{\preccurlyeq_{\mathrm{sc}}}
\newcommand{\sceq}{\asymp_{\mathrm{sc}}}

\newcommand{\op}{\mathrm{op}}

\newcommand{\GN}{\cite{GN}}

\begin{document}
	
        \title[\ShortTitle]{\MakeUppercase\Title}
	\author{\AuthorOne}
	\address{\AuthorOneAddr}
	
	\email{\AuthorOneEmail}

	\date{}
	\subjclass{\SubjectClassText}
	
	
	\begin{abstract}
		How much of a von Neumann algebra can be recovered from the ranges of
its operators? For a complex von Neumann algebra \(\mathscr{M}\), let
\(\operatorname{Aff}_s(\mathscr{M})\) denote the lattice of its operator
ranges, ordered by inclusion, with vector sum as join and intersection
as meet. We prove that two such lattices are isomorphic precisely when
the underlying algebras are normally Jordan \(*\)-isomorphic. This conclusion is optimal: we exhibit examples of non-isomorphic
von Neumann algebras of type~\(\mathrm{III}_\lambda\),
\(0<\lambda<1\), whose affiliated-subspace lattices are isomorphic.

For algebras without finite type~\(\mathrm{I}\) direct summands, we
classify the individual lattice isomorphisms: each is induced by a
unique real algebra isomorphism. The key observation is that the
lattice intrinsically detects algebraic complementarity of closed
operator ranges, allowing us to recover the bounded algebra from its
measurable-operator coordinatization. This also yields an exact
criterion for extending projection-lattice isomorphisms to the full
range lattice. For type~\(\mathrm{II}_1\) factors, we obtain a unique
trace-normalized form for the inducing map.

We characterize the realizable complete lattices and the realizable
lattices of finite height as precisely the finite products of
subspace lattices of finite-dimensional complex vector spaces. For
distributive lattices, we obtain a recognition criterion in terms of
increasing sequences in a complete Boolean algebra. In the general
case, we provide an analytic realizability criterion based on scalar
domination in the positive cone.
	\end{abstract}

	\maketitle%
        \thispagestyle{empty}%
    

\section{Introduction}\label{sec:introduction}

The domain of an affiliated operator contains information that is lost when
one replaces it by its closure. This is already visible in an
infinite-dimensional finite von Neumann algebra: distinct dense domains
have the same support projection,
although they may behave differently under sums and intersections. The
lattice of actual domains therefore provides a natural setting in which
to ask how much operator-algebraic structure survives after the operators
themselves have been forgotten.

Ghosh and Nayak \cite{GN} (see also \cite{ghosh2025thesis}) developed an algebraic and functorial framework
for affiliated operators in which the relevant domains are exactly the
subspaces
\[
 \Aff(\mathscr{M})=\{\ran a:a\in\mathscr{M}\},
 \qquad \mathscr{M}\subseteq\mathscr{B}(\mathcal{H}).
\]
These are the \emph{affiliated subspaces} of
\cite[Definition~3.7]{GN}. Their Theorem~5.3 identifies this family both
with the domains of affiliated operators in their sense and with the
domains and ranges of closed Murray--von Neumann affiliated operators,
without imposing density. The order is inclusion, and the lattice
operations are
\[
 \mathcal{V}\vee\mathcal{W}=\mathcal{V}+\mathcal{W},
 \qquad
 \mathcal{V}\wedge\mathcal{W}=\mathcal{V}\cap\mathcal{W}.
\]
In particular, no closure is taken in the join. Operator-range lattices
have a classical history: Fillmore--Williams \cite[p.~261]{FW}
observed the lattice property for ranges from a von Neumann algebra,
and Nordgren \cite{Nordgren1983} characterized generation by the closed
ranges. The work of Ghosh--Nayak adds the canonical functorial structure:
every unital normal \(*\)-homomorphism
\(\Phi:\mathscr{M}\to\mathscr{N}\) induces
\[
 \Phi^s_{\mathrm{aff}}(\ran a)=\ran\Phi(a);
\]
see \cite[Lemma~3.8, Theorem~3.10, and Remark~3.11]{GN}.
Consequently the isomorphism type of \(\Aff(\mathscr{M})\) is
independent of the faithful normal representation.

This functorial construction leads to three converse questions.
\begin{enumerate}[label=\textnormal{(Q\arabic*)},leftmargin=*]
\item Which equivalence relation on von Neumann algebras is determined
      by an isomorphism of their affiliated-subspace lattices?
\item Can nonisomorphic von Neumann algebras have isomorphic
      affiliated-subspace lattices?
\item Which abstract lattices occur as \(\Aff(\mathscr{M})\)?
\end{enumerate}
The first question has a further, more precise form: given a particular
lattice isomorphism, can one recover an algebra map that induces it?
This distinction between the classification of objects and the
classification of maps is central to the present paper.

\subsection{Classification of individual lattice isomorphisms}

Our principal result concerns algebras without finite type~I direct
summands. This class includes all algebras of types~\(\mathrm{II}\)
and~\(\mathrm{III}\), as well as type~\(\mathrm{I}_\infty\)
algebras. No continuity or orthogonality condition is imposed on a
lattice isomorphism.

\begin{maintheoremA}[Theorem~\ref{thm:range_map_classification}]
Let \(\mathscr{M}\) and \(\mathscr{N}\) be complex von Neumann
algebras without finite type~I direct summands. Every lattice
isomorphism
\[
 F:\Aff(\mathscr{M})\longrightarrow\Aff(\mathscr{N})
\]
is induced by a unique real algebra isomorphism
\(\rho:\mathscr{M}\to\mathscr{N}\), through
\[
 F(\ran a)=\ran\rho(a)\qquad(a\in\mathscr{M}).
\]
Equivalently, there exist a bounded invertible
\(b\in\mathscr{N}\) and a complex-linear normal Jordan
\(*\)-isomorphism \(J:\mathscr{M}\to\mathscr{N}\) such that
\[
 F(\ran a)
   =\ran\bigl(bJ((aa^*)^{1/2})\bigr)
   \qquad(a\in\mathscr{M}).
\]
Conversely, these formulas define lattice isomorphisms whenever the
stated algebraic data are given.
\end{maintheoremA}

Here a real algebra isomorphism is additive, real-linear,
multiplicative, and bijective; it is not required to preserve the
adjoint. For type~\(\mathrm{II}_1\) factors, the second description
has a canonical normalization: requiring \(b\) to be positive and
\(\tau_{\mathscr{N}}(b^2)=1\), where \(\tau_{\mathscr{N}}\)
is the normalized trace, makes both \(b\) and \(J\) unique
(Corollary~\ref{cor:ii1_normal_form}). Thus the theorem classifies
each individual lattice isomorphism, rather than only determining
which pairs of lattices are isomorphic.

The mechanism is the additional information carried by actual sums.
The complemented elements of \(\Aff(\mathscr{M})\) are exactly
the closed affiliated subspaces, by the classical complemented-range
theorem \cite[Theorem~2.3]{FW}. Hence \(F\) induces an order
isomorphism of projection lattices. Mori's theorem
\cite[Theorem~A]{Mori2020} lifts this map to an isomorphism of the
locally measurable operator rings. This lift need not preserve bounded
operators for an arbitrary projection-lattice isomorphism.
However, the full range lattice records whether two closed subspaces
sum algebraically to the whole Hilbert space. Applied to the range
and kernel of an idempotent, this property detects its boundedness.
We show that the lifted ring isomorphism therefore preserves bounded
idempotents. A two-by-two matrix decomposition then forces it to map
\(\mathscr{M}\) onto \(\mathscr{N}\).
The structure of real algebra isomorphisms of von Neumann algebras,
as recorded in \cite[Lemma~2.1]{Mori2020}, supplies the bounded
similarity. Finally, Nordgren's generation theorem
\cite[Theorem~3.4]{Nordgren1983} identifies the full lattice map
from its action on the closed ranges.

This argument also yields a precise extension criterion. For projections
\(p,q\in\mathscr{M}\), write
\[
 \mathsf{C}_{\mathscr{M}}(p,q)\quad\Longleftrightarrow\quad
 p\mathcal{H}+q\mathcal{H}=\mathcal{H}
 \ \hbox{and}\ p\mathcal{H}\cap q\mathcal{H}=\{0\}.
\]
This relation concerns actual algebraic complements. A complementary
pair in the ordered projection lattice can instead have a proper
dense sum.

\begin{maintheoremB}[Theorem~\ref{thm:projection_extension}]
Under the hypotheses of Theorem~A, a projection-lattice isomorphism
\(\theta:\mathscr{M}_{\mathrm{proj}}\to
\mathscr{N}_{\mathrm{proj}}\) extends to an isomorphism of the
affiliated-subspace lattices if and only if
\[
 \mathsf{C}_{\mathscr{M}}(p,q)
 \quad\Longleftrightarrow\quad
 \mathsf{C}_{\mathscr{N}}(\theta(p),\theta(q))
 \qquad(p,q\in\mathscr{M}_{\mathrm{proj}}).
\]
When it exists, the extension is unique.
\end{maintheoremB}

For every type~\(\mathrm{II}_1\) factor we construct a
projection-lattice automorphism that fails this criterion. Its
implementer is an unbounded measurable operator, and a bounded
graph is sent to the graph of an unbounded operator. The resulting
pair of closed subspaces has a proper dense sum. Thus restriction
from the range lattice to the projection lattice is injective but
not surjective in this case. We also prove directly that every
affiliated subspace of a type~\(\mathrm{II}_1\) factor is the sum
of two closed affiliated subspaces.

\subsection{Reconstruction of objects and the associative ambiguity}

For arbitrary von Neumann algebras, including the finite type~I
summands, the complete answer to (Q1) is Jordan reconstruction.

\begin{maintheoremC}[Theorem~\ref{thm:rigidity}]
For complex von Neumann algebras \(\mathscr{M},\mathscr{N}\),
\[
 \Aff(\mathscr{M})\cong\Aff(\mathscr{N})
 \quad\Longleftrightarrow\quad
 \mathscr{M}_{\mathrm{proj}}\cong\mathscr{N}_{\mathrm{proj}}
 \quad\Longleftrightarrow\quad
 \mathscr{M}\jiso\mathscr{N}.
\]
The last isomorphism is complex-linear and normal. No separability
or \(\sigma\)-finiteness hypothesis is required.
\end{maintheoremC}

Here the external inputs are the projection-order results of
Mori \cite{Mori2020,Mori2023} and Ayupov--Kudaybergenov
\cite{AK2021}, together with an explicit recognition of the
homogeneous finite type~I summands from order. In particular,
type~\(\mathrm{I}_2\) causes no exception to this statement
about isomorphism classes. It does cause an exception to general
claims about a prescribed projection-lattice map.

The Jordan conclusion gives the precise obstruction in (Q2).
Passing to the opposite algebra preserves the Jordan product and
the range-lattice isomorphism type. For every \(0<\lambda<1\),
Connes \cite{Connes1975} constructed a type~\(\mathrm{III}_\lambda\)
factor \(\mathscr{P}_\lambda\), acting on a separable Hilbert
space, that is not anti-isomorphic to itself. Consequently
\[
 \mathscr{P}_\lambda\not\cong\mathscr{P}_\lambda^{\mathrm{op}},
 \qquad
 \Aff(\mathscr{P}_\lambda)
       \cong\Aff(\mathscr{P}_\lambda^{\mathrm{op}}).
\]
For factors this is the only ambiguity: isomorphism of range
lattices means isomorphism or anti-isomorphism of the algebras.
For general algebras the orientation can vary across central
summands, and we give an example that is neither isomorphic nor
anti-isomorphic as a whole.

Individual maps behave differently in the abelian case. For every
\(t>0\), the rule \(\ran a\mapsto\ran a^t\) for positive
generators gives a lattice automorphism that fixes every closed
range, and can nevertheless move nonclosed ranges. Combined with
Nordgren's theorem, this gives an exact criterion for a range-lattice
automorphism to be determined by its restriction to the closed
ranges: the maximal abelian direct summand must be finite-dimensional.

\subsection{Realizability and the scope of the recognition results}

Question (Q3) requires control of the nonclosed elements as well as
of the projection lattice. Every range lattice is bounded and modular,
but these conditions are far from sufficient. We show that
\(\Aff(\mathscr{M})\) is complete if and only if
\(\mathscr{M}\) is finite-dimensional; equivalently, the range
lattice is complemented, has finite height, or admits suprema of
all increasing sequences. Hence a nontrivial complete lattice, or
a nontrivial lattice of finite height, is realizable precisely when
it has the form
\[
 \prod_{j=1}^{r}\Sub(\mathbb{C}^{n_j}),
 \qquad r<\infty,\quad n_j\geq1,
\]
with realizing algebra
\(\bigoplus_{j=1}^{r}\mathbb{M}_{n_j}(\mathbb{C})\).
A nontrivial finite lattice is realizable precisely when it is Boolean, and
no countably infinite lattice is realizable.

There is also an explicit characterization of all distributive
realizations. From a Boolean algebra \(B\), form the ordered
quotient \(\mathfrak{S}(B)\) of increasing sequences by mutual
comparison under uniform shifts of the index:
\[
 (b_n)\preccurlyeq_{\mathrm{sh}}(c_n)
 \quad\Longleftrightarrow\quad
 \exists k\geq0\ \forall n\geq0,\ b_n\leq c_{n+k}.
\]
A complete Boolean algebra is called \emph{von Neumann admissible}
if it admits a separating family of finite normal positive measures.
For a nontrivial bounded distributive lattice \(L\), we prove
\[
 L\text{ is realizable}
 \quad\Longleftrightarrow\quad
 B=\Comp(L)\text{ is von Neumann admissible and }
 L\cong\mathfrak{S}(B).
\]
Every realizing algebra is then abelian and is unique up to normal
\(*\)-isomorphism. The construction supplies concrete atomic and
diffuse examples, as well as distributive lattices that cannot be
realized.

For the unrestricted problem we give exact analytic coordinatizations.
One uses positive elements modulo scalar domination; another uses
increasing projection sequences, with comparison tested uniformly
against all normal states. These criteria apply to every realization,
but require analytic data in addition to the abstract lattice.
They do not assert a general characterization by lattice operations
alone. The finite-height and distributive recognition theorems give
complete answers within their respective classes.

\subsection{Conventions, antecedents, and organization}

The term ``affiliated subspace'' is also used for arbitrary subspaces
invariant under the commutant, for example in Hamhalter--Turilova
\cite{HT2013}. That convention allows subspaces beyond the operator
ranges considered here. Throughout this article the definition is
exactly that of \cite{GN}. Likewise, affiliated operators and
Murray--von Neumann affiliated operators retain their distinct
meanings from that paper.

Our range and ideal models use Douglas factorization
\cite[Theorem~1]{Douglas} in its von Neumann algebra form
\cite[Theorem~2.1]{Nayak2021}, \cite[Theorem~3.1]{GN}.
The principal-right-ideal formulas are closely related to
\cite[Lemma~3.1 and Proposition~3.5]{Nayak2021}.
The classical complemented-range and spectral descriptions are
recorded in \cite{FW}; generation by closed ranges is due to
Nordgren \cite{Nordgren1983}. In type~\(\mathrm{I}_\infty\),
the map theorem is connected with Fillmore--Longstaff
\cite{FL} and the operator-range preserver results of
Ding--Ji--Shi \cite{DJS2026}. The contribution of the map
classification is the passage from projection-order coordinatization
to preservation of the bounded coefficient algebra, followed by
the resulting exact extension criterion.

\S~\ref{sec:preliminaries} fixes the lattice and operator
conventions. \S~\ref{sec:models}--\ref{sec:structure}
develop the representation models and recover closed ranges,
corners, the center, finiteness, and atomicity.
\S~\ref{sec:complete} proves the completeness classification.
\S~\ref{sec:jordan} establishes Jordan invariance.
\S~\ref{sec:maps} proves the classification of individual
maps and the extension criterion, including the type~\(\mathrm{II}_1\)
normal form and nonextendible examples.
\S~\ref{sec:rigidity} treats object reconstruction in full generality.
\S~\ref{sec:abelian_recognition} and~\ref{sec:recognition}
treat realizability, and \S~\ref{sec:orientation} records
additional structure sufficient for associative reconstruction.

\section{Preliminaries on lattices and affiliated operators}
\label{sec:conventions}\label{sec:preliminaries}

\subsection{Notation and standing conventions}

All Hilbert spaces and von Neumann algebras are complex. Unless indicated
otherwise, the algebras are nonzero and unital, and their representations
are faithful, normal, and unital. If the zero algebra on the zero Hilbert space is admitted, the
one-element lattice is added to every relevant realization statement.
An isomorphism of von Neumann algebras means a complex-linear normal
\(*\)-isomorphism. The general lattice terminology is specified below.

\medskip
\noindent\textbf{Notation.}
We write \(\mathscr{M},\mathscr{N},\mathscr{A},\ldots\) for operator
algebras, \(\mathcal{H},\mathcal{K},\ldots\) for Hilbert spaces,
and \(\mathcal{U},\mathcal{V},\mathcal{W},\ldots\) for their
subspaces. Hilbert-space vectors are denoted by Greek letters
\(\xi,\eta,\zeta,\ldots\), including indexed vectors such as
\(\xi_n\). Lowercase Latin letters \(a,b,c,\ldots\) denote
bounded operators; in particular, projections and unitaries use
lowercase letters such as \(p,q\) and \(u,v\).
Affiliated operators are denoted by uppercase letters
\(T,S,R,\ldots\), without any implicit assertion that they
fail to be bounded. Unless a different representation is stated,
\(\mathscr{M}\subseteq\mathscr{B}(\mathcal{H})\) and
\(\mathscr{N}\subseteq\mathscr{B}(\mathcal{K})\).

We use \(\mathscr{B}(\mathcal{H})\) for the algebra of bounded,
everywhere-defined operators and \(1\) for the identity operator.
The matrix-algebra construction is written
\(\mathbb{M}_n(\mathscr{M})\).
The named range and null projections \(R(T)\) and \(N(T)\)
retain the notation of \GN; these symbols also apply to bounded
operators, as in \(R(a)\) and \(N(a)\).
Abstract lattices \(L,L'\), Boolean algebras \(B\), and abstract
lattice elements \(x,y,z\) retain ordinary type, even when the
lattice is subsequently realized by subspaces.
Maps between algebras or lattices are denoted by symbols such
as \(J,F,\Phi,\Psi\), and the center-valued trace by \(\tau\).
We write
\[
 \mathscr{M}_{\mathrm{proj}}=\{p\in\mathscr{M}:p=p^*=p^2\},
 \qquad
 Z(\mathscr{M})=\{a\in\mathscr{M}:ab=ba\text{ for all }b\in\mathscr{M}\}.
\]
The positive cone and self-adjoint part are denoted by
\(\mathscr{M}_+\) and \(\mathscr{M}_{\mathrm{sa}}\).
The commutant \(\mathscr{M}'\) consists of the operators in
\(\mathscr{B}(\mathcal{H})\) that commute with every element of
\(\mathscr{M}\). The opposite algebra \(\mathscr{M}^{\mathrm{op}}\)
has the same complex vector space and adjoint, with multiplication
\(a\cdot_{\mathrm{op}}b=ba\).
For projections \(p,q\), Murray--von Neumann equivalence
\(p\sim q\) means that \(v^*v=p\) and \(vv^*=q\) for some
\(v\in\mathscr{M}\). We write \(p\precsim q\) if \(p\) is
equivalent to a subprojection of \(q\).

\subsection{Orders, lattices, and maps}\label{subsec:lattice_basics}
\label{subsec:lattice_maps}

We use the conventions of \cite[Chs.~1, 2, 4, and 7]{DaveyPriestley}
and \cite[Chs.~I, II, IV, V, IX, and X]{Birkhoff1948}.
All lattices are nonempty. Bounds and completeness are specified
when needed.

\begin{definition}\label{def:lattice}
A \emph{partial order} is a reflexive, antisymmetric, transitive
relation \(\leq\). For \(E\subseteq L\), an upper bound
(or \emph{majorant}) lies above every element of \(E\); the
least upper bound, when it exists, is its \emph{supremum}
\(\bigvee_LE\). Lower bounds and the \emph{infimum}
\(\bigwedge_LE\) are defined dually. An element of \(E\) is
\emph{minimal} if no strictly smaller element belongs to \(E\),
and \emph{least} if it lies below all of \(E\); maximal and
greatest are the dual notions.
A \emph{lattice} is an ordered set in which every pair has a
join \(x\vee y\) and a meet \(x\wedge y\). It is
\emph{bounded} if it has least and greatest elements \(0,1\),
and \emph{nontrivial} if it has more than one element.
A \emph{finite lattice} has finitely many elements.
\end{definition}

Equivalently, the lattice operations are associative, commutative,
and idempotent and satisfy the absorption identities. They determine
the order by \(x\leq y\iff x\wedge y=x\iff x\vee y=y\);
see \cite[Ch.~II, \S3, Theorem~1]{Birkhoff1948}.
A \emph{preorder} is reflexive and transitive. Its quotient by
mutual comparison is partially ordered by
\([x]\leq[y]\iff x\preccurlyeq y\). The assertion that such
a quotient is a lattice will always be proved separately.

\begin{definition}\label{def:lattice_maps}
A map is \emph{order preserving} if it preserves \(\leq\),
an \emph{order embedding} if it preserves and reflects
\(\leq\), and an \emph{order isomorphism} if it is a bijective
order embedding. A \emph{lattice homomorphism} preserves both
binary operations; a \emph{bounded} lattice homomorphism also
preserves \(0,1\). An injective lattice homomorphism is a
\emph{lattice embedding}. A \emph{lattice isomorphism} is a
bijective lattice homomorphism, equivalently an order isomorphism;
an \emph{automorphism} is an isomorphism onto the same lattice.
\end{definition}

An order isomorphism preserves every supremum and infimum that
exists. An order embedding need not preserve joins computed in
its codomain; see \cite[Ch.~II, \S5]{Birkhoff1948}.

\begin{definition}\label{def:interval}
An \emph{ordered subset} carries the restricted order. A
\emph{sublattice} is a nonempty subset closed under the ambient
binary operations; it need not contain the ambient bounds.
For \(s\leq t\), the \emph{interval}
\([s,t]_L=\{x\in L:s\leq x\leq t\}\) is a bounded
sublattice with bounds \(s,t\). In particular, \([0,x]_L\)
is the \emph{lower interval} at \(x\).
The sublattice \(\langle E\rangle_{\mathrm{Lat}}\) generated
by a nonempty subset \(E\) consists of all finite expressions
in elements of \(E\) using \(\vee,\wedge\).
\end{definition}

An ordered subset can be a lattice in its own right while having
joins different from those in the ambient lattice: the candidates
for a least upper bound have changed. The order itself remains
the restricted order. Product lattices \(\prod_i L_i\) have
coordinatewise order and operations, and, when the factors are
complete, coordinatewise suprema and infima
\cite[Ch.~I, \S7; Ch.~II, \S4]{Birkhoff1948}.

\subsection{Completeness and height}\label{subsec:lattice_completeness}

\begin{definition}\label{def:complete_lattice}
A lattice is \emph{complete} if every subset, including the empty
set, has a supremum and an infimum. It is then bounded, with
\(\bigvee\varnothing=0\) and \(\bigwedge\varnothing=1\).
A \emph{directed set} is a nonempty ordered set in which every
pair has an upper bound. A net \((x_\alpha)\) indexed by a
directed set is \emph{increasing} if
\(\alpha\leq\beta\Rightarrow x_\alpha\leq x_\beta\),
and \emph{decreasing} if the latter inequality is reversed.
An increasing sequence has \(x_n\leq x_{n+1}\).
\end{definition}

Completeness refers to the order, not to a topology. The weaker
requirement that every increasing sequence have a supremum is
equivalent, in a bounded lattice, to the existence of all countable
joins: use the partial joins of a sequence. It does not assert
the existence of countable meets
\cite[Ch.~IV, \S1]{Birkhoff1948}.

\begin{definition}\label{def:height}
A \emph{chain} is a subset whose elements are pairwise comparable.
The strict chain \(x_0<\cdots<x_n\) has length \(n\).
The \emph{height} of \(L\) is the supremum of these lengths,
in \(\mathbb{N}_0\cup\{\infty\}\). The lattice has
\emph{finite height} if the lengths have a uniform finite bound.
\end{definition}

This is the strict-step convention in \cite[Ch.~I, \S9]{Birkhoff1948}.
It is stronger than requiring each chain to be finite and does
not mean that the lattice is finite. For a vector space over a field
\(\mathcal{E}\), write \(\Sub(\mathcal{E})\) for its subspace
lattice, with sum and intersection. Then
\(\operatorname{ht}(\Sub(\mathbb{C}^n))=n\), although this
lattice is infinite when \(n\geq2\).

\begin{lemma}\label{lem:finiteheight_complete}
Every lattice of finite height is bounded and complete.
\end{lemma}
\begin{proof}
There are a minimal element \(m\) and a maximal element \(u\).
The equations \(m\wedge x=m\) and \(u\vee x=u\) make them
the bounds. For a nonempty subset \(E\), the set of its nonempty
finite joins is directed and has a maximal, hence greatest,
element. That element is \(\bigvee E\). The dual argument gives
all infima; empty bounds are already available. See also
\cite[Ch.~IV, \S1, p.~49]{Birkhoff1948}.
\end{proof}

\subsection{Complements and lattice identities}
\label{subsec:lattice_complements}

\begin{definition}\label{def:complemented_lattice}
In a bounded lattice, \(y\) is a \emph{complement} of \(x\)
if \(x\wedge y=0\) and \(x\vee y=1\). An element is
\emph{complemented} if it has a complement; a lattice is
complemented if all its elements are. Write
\(\Comp(L)=\{x\in L:x\text{ is complemented}\}\), with
the inherited order. A \emph{relative complement} of \(x\)
in \([s,t]_L\) is a complement with respect to the bounds
\(s,t\). A lattice is \emph{relatively complemented} if each
of its intervals is complemented.
\end{definition}

Complements need not be unique, and \(\Comp(L)\) need not
be a sublattice \cite[Ch.~II, \S6]{Birkhoff1948}.
An \emph{orthocomplementation} is an additional order-reversing
involution \(x\mapsto x^\perp\) such that
\(x\wedge x^\perp=0\) and \(x\vee x^\perp=1\)
\cite[\S1, p.~598]{MacLaren}. Lattice isomorphisms are not
required to preserve a chosen orthocomplementation.

\begin{definition}\label{def:lattice_identities}
A lattice is \emph{modular} if
\[
 x\leq z\quad\Longrightarrow\quad
 x\vee(y\wedge z)=(x\vee y)\wedge z.
\]
It is \emph{distributive} if
\(x\wedge(y\vee z)=(x\wedge y)\vee(x\wedge z)\)
and its dual identity hold for all \(x,y,z\).
A \emph{Boolean algebra} is a bounded distributive complemented
lattice; a \emph{complete Boolean algebra} is additionally complete.
\end{definition}

See \cite[Ch.~4]{DaveyPriestley} and
\cite[Ch.~V, \S1; Ch.~IX, \S1; Ch.~X, \S1]{Birkhoff1948}.
Every distributive lattice is modular; \(\Sub(\mathbb{C}^2)\)
shows that the converse fails.

\begin{lemma}[Complemented elements in the distributive case]
\label{lem:boolean_core}
If \(L\) is bounded and distributive, then \(\Comp(L)\)
is a Boolean sublattice containing \(0,1\).
\end{lemma}
\begin{proof}
If \(y,z\) both complement \(x\), distributivity gives
\(y=y\wedge(x\vee z)=y\wedge z=z\).
If \(x',y'\) complement \(x,y\), then \(x'\wedge y'\)
complements \(x\vee y\), and \(x'\vee y'\) complements
\(x\wedge y\). See \cite[Ch.~X, \S1, Theorems~1--2]{Birkhoff1948}.
\end{proof}

\subsection{Atoms, centers, and closure}\label{subsec:lattice_structure}

\begin{definition}\label{def:atoms}
An \emph{atom} of a lattice with least element \(0\) is a
minimal nonzero element. The lattice is \emph{atomic} if every
nonzero element majorizes an atom, and \emph{atomistic} if each
element is the supremum of the atoms below it. The existence of
these suprema is part of atomisticity; completeness is not assumed.
\end{definition}

We use the distinction in \cite[Ch.~11, p.~124 and Exercise~8,
p.~128]{Nation}. The three-element chain is atomic but not
atomistic.

\begin{definition}\label{def:lattice_center}
An element \(z\) of a bounded lattice \(L\) is \emph{central}
if it has a complement \(w\) for which
\[
 x\longmapsto(x\wedge z,x\wedge w)
 \quad\text{is an isomorphism}\quad
 L\longrightarrow[0,z]_L\times[0,w]_L
\]
with inverse \((u,v)\mapsto u\vee v\).
The set of these elements is the \emph{lattice center}
\(\operatorname{Cen}(L)\).
\end{definition}

This is the direct-factor description in
\cite[Ch.~II, \S\S9--10]{Birkhoff1948}; it distinguishes
\(\operatorname{Cen}(L)\) from the algebra center \(Z(\mathscr M)\).

\begin{definition}\label{def:closure_operator}
A \emph{closure operator} on an ordered set is an extensive,
order-preserving idempotent map \(c\): thus \(x\leq c(x)\),
\(x\leq y\Rightarrow c(x)\leq c(y)\), and
\(c(c(x))=c(x)\). Its fixed points are its \emph{closed elements}.
\end{definition}

If every \(x\) has a least majorant in an ordered subset \(C\),
then \(c_C(x)=\min\{z\in C:x\leq z\}\) is a closure
operator with fixed-point set \(C\)
\cite[\S5.7, p.~49]{PriestleyPrimer}. A closure operator need
not preserve meets. In particular, the existence of least
complemented majorants is not assumed for a general bounded
lattice; it will be proved for affiliated-subspace lattices.

\subsection{The Ghosh--Nayak framework}\label{subsec:gn_framework}

We retain the following conventions from \GN.

\begin{enumerate}[label=(\roman*),leftmargin=*]
\item An \emph{unbounded operator} is a not-necessarily-bounded linear
operator whose domain and range are subspaces of the ambient Hilbert
space. Neither density of the domain nor closedness is implicit.
\item \(\mathscr{B}(\mathcal{H})\) consists of bounded, everywhere-defined operators.
The projections \(R(T)\) and \(N(T)\) project onto
\(\overline{\ran T}\) and \(\overline{\nul T}\), respectively.
\item The Kaufman inverse \(T^\dagger\) has domain \(\ran T\) and sends
\(T\xi\) to \((1-N(T))\xi\). In particular, for a bounded projection \(p\),
\(p^\dagger\) is the identity restricted to \(p\mathcal{H}\); it is not the
everywhere-defined operator \(p\).
\item An \emph{affiliated operator} has the form
\[
 T=a/b=ab^\dagger,\qquad a,b\in \mathscr{M},\qquad \nul b\subseteq\nul a.
\]
Its domain is exactly \(\ran b\). The set of these operators is
\(\mathscr{M}_{\mathrm{aff}}\).
\item An \emph{MvN-affiliated operator} is closed and satisfies
\(u^*Tu=T\) for every unitary \(u\in \mathscr{M}'\).
Density is not part of Definition~2.19 of \GN.
Theorem~5.4(i) of that paper identifies
\[
 \mathscr{M}_{\mathrm{aff}}^{\mathrm{MvN}}
   =\mathscr{M}_{\mathrm{aff}}^{c}
   =\{T\in \mathscr{M}_{\mathrm{aff}}:T\text{ is closed}\}.
\]
This is not an identification of \(\mathscr{M}_{\mathrm{aff}}\) with the
usual ring of densely defined measurable operators.
\item Sums and products of unbounded operators use their actual natural
domains. An operator is \emph{pre-closed}, or \emph{closable}, if the
closure of its graph is the graph of an operator. For closed inputs,
the strong sum or product is the closure of the ordinary operation
when that operation is pre-closed; see \GN, Definition~2.3.
The generalized adjoint is the one in \GN, Definition~2.13.
\end{enumerate}

Our central object is exactly \GN, Definition~3.7:
\[
 \Aff(\mathscr{M})=\{\ran a:a\in \mathscr{M}\}.
\]
Its order is inclusion, and its binary operations are
\begin{equation}\label{eq:latticeops}
 \mathcal{V}\vee \mathcal{W}=\mathcal{V}+\mathcal{W},\qquad \mathcal{V}\wedge \mathcal{W}=\mathcal{V}\cap \mathcal{W}.
\end{equation}
No closure is taken in the join. Theorem~5.3 of \GN\ also identifies
these subspaces with the domains of affiliated operators and with
the domains, or ranges, of MvN-affiliated operators, without a density
requirement.

For completeness, the bounded-operator formulas underlying
\eqref{eq:latticeops} are as follows. If
\[
 t_{a,b}=\begin{pmatrix}a&-b\\0&0\end{pmatrix},\qquad
 q=N(t_{a,b})\in \mathbb{M}_2(\mathscr{M}),
\]
then \GN, Theorem~3.5, gives
\begin{align}
 \ran (a)+\ran (b)&=\ran(aa^*+bb^*)^{1/2},\label{eq:sum}\\
 \ran (a)\cap\ran (b)&=\ran(aq_{11}a^*)^{1/2},\label{eq:meet}\\
 a^{-1}(\ran b)&=\ran(q_{11})^{1/2}.\label{eq:preimage}
\end{align}
The symbol \(a^{-1}(\ran b)\) in the last formula denotes a
set-theoretic inverse image.

For a unital normal \(*\)-homomorphism \(\Phi:\mathscr{M}\to \mathscr{N}\), the induced map
from \GN, Theorem~3.10, is
\begin{equation}\label{eq:functor}
 \Phi_{\mathrm{aff}}^s(\ran a)=\ran\Phi(a).
\end{equation}
It preserves \(0,1\), both binary lattice operations, and closure:
\[
 \Phi_{\mathrm{aff}}^s(\overline{\mathcal{V}})
     =\overline{\Phi_{\mathrm{aff}}^s(\mathcal{V})}.
\]
In particular it preserves density. All uses of this functor below
retain the normality hypothesis.

\section{Two representation models}\label{sec:models}

\subsection{Douglas factorization}

We use the classical Douglas factorization theorem
\cite[Theorem~1]{Douglas} in its von Neumann algebra form
\cite[Theorem~2.1]{Nayak2021} and \GN, Theorem~3.1:
\begin{equation}\label{eq:douglas}
\begin{split}
 \ran a\subseteq\ran b
 &\Longleftrightarrow a=bc\text{ for some }c\in \mathscr{M}\\
 &\Longleftrightarrow aa^*\leq \kappa bb^*
                   \text{ for some real }\kappa>0.
\end{split}
\end{equation}
When these conditions hold, \(b^\dagger a\) is bounded and belongs
to \(\mathscr{M}\). Also,
\begin{equation}\label{eq:positivegenerator}
 \ran a=\ran|a^*|=\ran(aa^*)^{1/2}.
\end{equation}

\subsection{Positive elements modulo scalar domination}
\label{subsec:scalar-domination}
\begin{definition}
For \(a,b\in \mathscr{M}_+\), write \(a\scdom b\) if \(a\leq \kappa b\)
for some \(\kappa>0\), and write \(a\sceq b\) if both
\(a\scdom b\) and \(b\scdom a\).
Let
\[
 \mathfrak{D}(\mathscr{M})=\mathscr{M}_+/{\sceq},
 \qquad [a]\leq[b]\ \Longleftrightarrow\ a\scdom b.
\]
This is scalar domination of positive elements, not Cuntz
subequivalence.
\end{definition}

\begin{proposition}\label{prop:cone}
The map
\[
 \mathfrak{D}(\mathscr{M})\longrightarrow\Aff(\mathscr{M}),
 \qquad [a]\longmapsto\ran (a^{1/2}),
\]
is an order isomorphism. In these coordinates,
\([a]\vee[b]=[a+b]\).
\end{proposition}
\begin{proof}
Apply \eqref{eq:douglas} to \(a^{1/2},b^{1/2}\).
The resulting equivalence proves well-definedness, injectivity,
and preservation and reflection of order. Surjectivity follows by
taking the positive element \(aa^*\) for a generator \(a\).
Formula~\eqref{eq:sum} proves the join formula.
\end{proof}

In particular, the range lattice depends only on the ordered
positive cone, with comparison up to positive scalar multiples.
The numerical constants are forgotten, but the existence of a
single uniform constant is retained. This uniformity is crucial
in infinite central decompositions.

\subsection{Algebraic principal right ideals}

The following model is the range-theoretic form of the one-sided
ideal comparisons in \cite[Lemma~3.1 and Proposition~3.5]{Nayak2021}.
That paper states the corresponding left-ideal formulas; passing
to adjoints gives the right-ideal convention used here.

\begin{proposition}\label{prop:ideals}
Let \(\PrId_r(\mathscr{M})=\{a\mathscr{M}:a\in \mathscr{M}\}\), where the ideals are
algebraic and need not be norm closed. Then
\[
 \ran (a)\longmapsto a\mathscr{M}
\]
is a lattice isomorphism from \(\Aff(\mathscr{M})\) onto
\(\PrId_r(\mathscr{M})\), whose operations are ordinary ideal sum and
intersection.
\end{proposition}
\begin{proof}
By \eqref{eq:douglas},
\[
 \ran a\subseteq\ran b
 \Longleftrightarrow a\in b\mathscr{M}
 \Longleftrightarrow a\mathscr{M}\subseteq b\mathscr{M}.
\]
For intersections, choose \(c\in \mathscr{M}\) with
\(\ran c=\ran a\cap\ran b\). Then \(x\in a\mathscr{M}\cap b\mathscr{M}\)
if and only if \(\ran x\subseteq\ran c\), equivalently \(x\in c\mathscr{M}\).

For sums, put \(d=(aa^*+bb^*)^{1/2}\).
The inclusion \(a\mathscr{M}+b\mathscr{M}\subseteq d\mathscr{M}\) follows from Douglas.
The two block operators
\[
 \begin{pmatrix}d&0\\0&0\end{pmatrix},
 \qquad
 \begin{pmatrix}a&b\\0&0\end{pmatrix}
\]
have the same range. Douglas factorization in \(\mathbb{M}_2(\mathscr{M})\)
therefore supplies \(x,y\in \mathscr{M}\) with \(d=ax+by\).
Consequently \(d\mathscr{M}=a\mathscr{M}+b\mathscr{M}\).
\end{proof}

\begin{corollary}\label{cor:modular}
\(\Aff(\mathscr{M})\) is a bounded modular lattice.
\end{corollary}
\begin{proof}
The lattice \(\operatorname{Id}_r(\mathscr{M})\) of all algebraic right
ideals of \(\mathscr{M}\) is the submodule lattice of the right regular
module \(\mathscr{M}_{\mathscr{M}}\). It is a complete modular lattice, with join
given by ideal sum and meet by intersection; see
Anderson--Fuller \cite[Proposition~2.5, p.~31]{AndersonFuller}.
The cited statement is formulated for left modules and applies
here by viewing \(\mathscr{M}_{\mathscr{M}}\) as a left \(\mathscr{M}^{\op}\)-module.
In particular, for right ideals \(\mathfrak{I},\mathfrak{J},\mathfrak{K}\) with \(\mathfrak{I}\subseteq \mathfrak{K}\),
\[
 \mathfrak{I}+(\mathfrak{J}\cap \mathfrak{K})=(\mathfrak{I}+\mathfrak{J})\cap \mathfrak{K}.
\]
By Proposition~\ref{prop:ideals}, the principal right ideals
are closed under these same sum and intersection operations.
Thus \(\PrId_r(\mathscr{M})\) is a sublattice of
\(\operatorname{Id}_r(\mathscr{M})\) and inherits the modular identity.
It contains the least ideal \(\{0\}\) and the greatest ideal
\(\mathscr{M}\), so it is bounded. The lattice isomorphism
\(\Aff(\mathscr{M})\cong\PrId_r(\mathscr{M})\) from
Proposition~\ref{prop:ideals} now proves the assertion.
\end{proof}

\medskip
Thus nonmodularity is an immediate obstruction to realizability.
This conclusion concerns the full range lattice; the projection
lattice recovered below can be nonmodular because it has a different
join.

\section{Recovering closed subspaces and corners}\label{sec:closure}

\subsection{Complementation and closure}

Recall from Definition~\ref{def:complemented_lattice} that, for a bounded lattice \(L\),
\[
 \Comp(L)=\{x\in L:\exists y\in L,\ x\wedge y=0,\
                                      x\vee y=1\}.
\]
We equip this set with the order inherited from \(L\):
\[
 x\le_{\Comp(L)}y
 \quad\Longleftrightarrow\quad
 x\le_L y
 \qquad(x,y\in\Comp(L)).
\]
For \(L=\Aff(\mathscr{M})\), this is simply inclusion of subspaces.
At this stage we assert only that \(\Comp(L)\) is an ordered
subset. To call it a \emph{sublattice} of \(L\) would require
the additional closure conditions
\[
 x\vee_L y\in\Comp(L),\qquad x\wedge_L y\in\Comp(L)
 \qquad(x,y\in\Comp(L)).
\]
These conditions have not been assumed. Even if the inherited
order makes \(\Comp(L)\) a lattice in its own right, its joins
and meets are computed among elements of \(\Comp(L)\), and
need not agree with those computed among all elements of \(L\).
The ordering itself does not change.

\begin{theorem}[Complemented ranges]\label{thm:complemented}
An element of \(\Aff(\mathscr{M})\) is complemented if and only if
it is closed. Consequently
\[
 \Comp(\Aff(\mathscr{M}))=\{p\mathcal{H}:p\in\PP{\mathscr{M}}\}
\]
as ordered sets.
\end{theorem}

This is the relative version of the classical theorem of Dixmier
recorded in Fillmore--Williams \cite[Theorem~2.3]{FW}.
We include a bounded-operator proof.

\begin{proof}
A closed range \(\mathcal{V}\) equals \(R(a)\mathcal{H}\) for a generator \(a\in \mathscr{M}\).
Its orthogonal complement \((1-R(a))\mathcal{H}\) belongs to \(\Aff(\mathscr{M})\)
and is a lattice complement.

Conversely, put \(\mathcal{V}=\ran a\) and \(\mathcal{W}=\ran b\), and suppose
that \(\mathcal{V}+\mathcal{W}=\mathcal{H}\) and \(\mathcal{V}\cap \mathcal{W}=\{0\}\). Every \(\xi\in \mathcal{H}\)
then has a unique \emph{algebraic} decomposition \(\xi=\eta+\zeta\)
with \(\eta\in \mathcal{V}\) and \(\zeta\in \mathcal{W}\). Indeed, if
\(\eta+\zeta=\eta'+\zeta'\), then
\[
 \eta-\eta'=\zeta'-\zeta\in \mathcal{V}\cap \mathcal{W}=\{0\},
\]
so \(\eta=\eta'\) and \(\zeta=\zeta'\). Closedness of either summand
has not been assumed.

By \eqref{eq:sum}, the positive operator
\(d=(aa^*+bb^*)^{1/2}\) is onto. Since \(d=d^*\),
\(\nul d=(\ran d)^\perp=\{0\}\). Thus \(d\) is boundedly
invertible, and functional calculus gives \(d^{-2}\in \mathscr{M}\).
Define the bounded operators
\[
 e=aa^*d^{-2}\in \mathscr{M},\qquad f=bb^*d^{-2}\in \mathscr{M}.
\]
Then \(e+f=1\), \(\ran e\subseteq\ran a\), and
\(\ran f\subseteq\ran b\). In particular,
\(\xi=e\xi+f\xi\) is a \(\mathcal{V}\)-plus-\(\mathcal{W}\) decomposition for every
\(\xi\in \mathcal{H}\).

For \(\eta\in \mathcal{V}\), compare the two decompositions
\[
 \eta=\eta+0=e\eta+f\eta.
\]
Their uniqueness gives \(e\eta=\eta\) and \(f\eta=0\).
Equivalently, \(f\eta=\eta-e\eta\) belongs to both \(\mathcal{V}\) and \(\mathcal{W}\),
and must therefore vanish. Likewise, for \(\zeta\in \mathcal{W}\),
comparison of \(\zeta=0+\zeta=e\zeta+f\zeta\) gives \(e\zeta=0\) and \(f\zeta=\zeta\).
Consequently \(e\) acts as the identity on \(\mathcal{V}\), and
every vector \(e\xi\) lies in \(\mathcal{V}\). Hence
\[
 e^2\xi=e(e\xi)=e\xi\qquad(\xi\in \mathcal{H}),
\]
so \(e^2=e\). Moreover, \(\ran e=\mathcal{V}\): one inclusion was
already established, and the other follows from \(\eta=e\eta\)
for every \(\eta\in \mathcal{V}\).

Finally, \(\eta\in \mathcal{V}\) implies \((1-e)\eta=0\), whereas
\((1-e)\xi=0\) implies \(\xi=e\xi\in \mathcal{V}\). Therefore
\[
 \ran a=\mathcal{V}=\ran e=\nul(1-e).
\]
Since \(1-e\) is bounded, its kernel is closed. Thus \(\mathcal{V}\)
is closed, and the same argument with \(f\) proves that
\(\mathcal{W}=\ran b\) is closed. The operator \(e\) is a bounded
idempotent giving the \(\mathcal{V}\)-component along \(\mathcal{W}\);
it need not be self-adjoint and is not being asserted to
be an orthogonal projection.
\end{proof}

\begin{corollary}[Intrinsic closure]\label{cor:closure}
For \(L=\Aff(\mathscr{M})\), the expression
\[
 c_L(x)=\min\{p\in\Comp(L):x\leq p\}
\]
exists and equals Hilbert-space closure.
Every lattice isomorphism \(F:\Aff(\mathscr{M})\to\Aff(\mathscr{N})\) satisfies
\[
 F(c_L(x))=c_{L'}(F(x)).
\]
It therefore preserves density and induces an order isomorphism
\(\PP{\mathscr{M}}\cong\PP{\mathscr{N}}\).
\end{corollary}
\begin{proof}
For \(x=\ran a\), the least closed affiliated majorant is
\(R(a)\mathcal{H}=\overline{\ran a}\). Complementation and the
least-majorant property are expressed entirely in the order.
\end{proof}

For \(L=\Aff(\mathscr{M})\), Theorem~\ref{thm:complemented}
identifies the core \(\Comp(L)\), ordered by inclusion,
with the ordered projection lattice \(\PP{\mathscr{M}}\).
It is therefore a complete lattice in this same inherited
order. For closed affiliated subspaces \(\mathcal{C},\mathcal{D}\), its meet
agrees with the meet in \(L\):
\[
 \mathcal{C}\wedge_{\Comp(L)}\mathcal{D}=\mathcal{C}\cap \mathcal{D}=\mathcal{C}\wedge_L\mathcal{D}.
\]
Its join, however, is
\begin{equation}\label{eq:corejoin}
 \mathcal{C}\vee_{\Comp(L)}\mathcal{D}
 =c_L(\mathcal{C}\vee_L\mathcal{D})=\overline{\mathcal{C}+\mathcal{D}},
\end{equation}
whereas \(\mathcal{C}\vee_L\mathcal{D}=\mathcal{C}+\mathcal{D}\).
Indeed, \(\mathcal{C}+\mathcal{D}\) is the least affiliated subspace containing
both \(\mathcal{C}\) and \(\mathcal{D}\), while \(\overline{\mathcal{C}+\mathcal{D}}\) is the
least \emph{closed} affiliated subspace containing them.
In projection notation,
\[
 \overline{p\mathcal{H}+q\mathcal{H}}
 =(p\vee_{\PP{\mathscr{M}}}q)\mathcal{H}
 \qquad(p,q\in\PP{\mathscr{M}}).
\]
Thus both lattices use inclusion as their ordering, but
the candidates for a least upper bound belong to different
sets. If \(\mathcal{C}+\mathcal{D}\) is not closed, the two joins differ and
\(\Comp(L)\) is not closed under the join operation of \(L\).
It is in this sense that the core need not be a sublattice
of the full range lattice.
An order isomorphism of these complete cores preserves all their
suprema and infima. This does not assert the existence of those
suprema in \(L\).

\medskip
\noindent\textbf{An example distinguishing the two joins.}
Let \(\mathcal{H}_0=\ell^2(\N)\), with standard orthonormal basis
\((\xi_n)_{n\ge1}\). Let \(t\xi_n=2^{-n}\xi_n\), and take
\(\mathscr{M}=\mathscr{B}(\mathcal{H})\) on \(\mathcal{H}=\mathcal{H}_0\oplus \mathcal{H}_0\). The range of \(t\)
is dense because it contains every finitely supported vector.
It is proper: the vector \(\eta=\sum_{n\ge1}2^{-n}\xi_n\)
belongs to \(\mathcal{H}_0\), but \(t\xi=\eta\) would force every coordinate
of \(\xi\) to equal \(1\), which is impossible for \(\xi\in \mathcal{H}_0\).
Thus \(\ran t\) is not closed.
The subspaces
\[
 \mathcal{C}=\mathcal{H}_0\oplus\{0\},\qquad
 \mathcal{D}=\{(\xi,t\xi):\xi\in \mathcal{H}_0\}
\]
are closed; the second is closed because \(t\) is bounded.
They are therefore affiliated with \(\mathscr{B}(\mathcal{H})\), and
\[
 \mathcal{C}+\mathcal{D}=\mathcal{H}_0\oplus\ran t\subsetneq \mathcal{H},
 \qquad \overline{\mathcal{C}+\mathcal{D}}=\mathcal{H}.
\]
Consequently, their join in \(\Aff(\mathscr{B}(\mathcal{H}))\) is
\(\mathcal{H}_0\oplus\ran t\), while their join among the closed
affiliated subspaces is \(\mathcal{H}\). This gives an explicit
instance of \eqref{eq:corejoin} with different joins.

\begin{example}[Orthogonality is additional structure]\label{ex:similarity}
In \(\mathbb{M}_2(\C)\), let \(s=\operatorname{diag}(2,1)\).
The map \(\mathcal{V}\mapsto s\mathcal{V}\) is a lattice automorphism, but the
orthogonal lines \(\C(1,1)\) and \(\C(1,-1)\) map to the
nonorthogonal lines \(\C(2,1)\) and \(\C(2,-1)\).
Thus the chosen orthocomplementation is not preserved by all
automorphisms of the underlying lattice. Dye's orthogonality
theorem cannot be invoked solely from the existence of a lattice
isomorphism.
\end{example}

\subsection{Every lower interval is a corner range lattice}

We use the order-interval notation of Definition~\ref{def:interval}:
\[
 [s,t]_L=\{x\in L:s\leq x\leq t\}.
\]
Its order and binary operations are inherited from \(L\),
while its least and greatest elements are \(s\) and \(t\).
In particular, the greatest element of \([0,x]_L\) is \(x\).

In particular, in \(L=\Aff(\mathscr{M})\), the symbol \(0\) denotes
the zero subspace \(\{0\}\), and
\[
 [0,\mathcal{V}]_{\Aff(\mathscr{M})}
   =\{\mathcal{W}\in\Aff(\mathscr{M}):\mathcal{W}\subseteq \mathcal{V}\}.
\]
This interval consists only of the \(\mathscr{M}\)-affiliated subspaces
contained in \(\mathcal{V}\). Its order is inclusion, its operations
are \(\mathcal{W}_1+\mathcal{W}_2\) and \(\mathcal{W}_1\cap \mathcal{W}_2\), and its greatest
element is \(\mathcal{V}\). In particular, no closure is taken in
its join.

For a projection \(p\in \mathscr{M}\), the \emph{corner algebra}
\[
 p\mathscr{M}p=\{pap:a\in \mathscr{M}\}
\]
is regarded as a von Neumann algebra on the Hilbert space
\(p\mathcal{H}\), with identity \(p|_{p\mathcal{H}}\). Accordingly,
\(\Aff(p\mathscr{M}p)\) means the lattice of actual ranges of operators
in this algebra acting on \(p\mathcal{H}\). These ranges may also be
viewed as subspaces of \(\mathcal{H}\).

\begin{proposition}\label{prop:interval}
Let \(\mathcal{V}\in\Aff(\mathscr{M})\), choose a positive generator \(a\in \mathscr{M}_+\)
with \(\mathcal{V}=\ran a\), and put \(p=R(a)\), so that
\(p\mathcal{H}=\overline{\mathcal{V}}\). Here \(\mathscr{M}_+\) denotes the positive
operators in \(\mathscr{M}\), and \(R(a)\) is the orthogonal projection
onto \(\overline{\ran a}\). Then there are lattice isomorphisms
\[
 [0,\mathcal{V}]_{\Aff(\mathscr{M})}\cong\Aff(p\mathscr{M}p)
          \cong[0,p\mathcal{H}]_{\Aff(\mathscr{M})}.
\]
Consequently, for \(L=\Aff(\mathscr{M})\),
\[
 [0,x]_L\cong[0,c_L(x)]_L
 \qquad(x\in L),
\]
where \(c_L(x)\) is the least complemented majorant from
Corollary~\ref{cor:closure}, namely the Hilbert-space closure
of \(x\). The same assertion holds after transport to any
abstract lattice isomorphic to \(\Aff(\mathscr{M})\).
\end{proposition}
\begin{proof}
If \(\mathcal{V}=\{0\}\), all three lattices have one element.
Otherwise, since \(a\) is positive,
\(\nul a=(p\mathcal{H})^\perp\) and \(a=ap=pa\). Thus
\[
 a_0:=a|_{p\mathcal{H}}:p\mathcal{H}\longrightarrow \mathcal{V}
\]
is a linear bijection. Its inverse is defined on \(\mathcal{V}\);
we do not assert that it is bounded for the norm inherited
from \(\mathcal{H}\). Define
\[
 F_a:\Aff(p\mathscr{M}p)\longrightarrow[0,\mathcal{V}]_{\Aff(\mathscr{M})},
 \qquad F_a(\mathcal{U})=a\mathcal{U}=\{a\xi:\xi\in \mathcal{U}\}.
\]
If \(\mathcal{U}=\ran_{p\mathcal{H}}d\) with \(d\in p\mathscr{M}p\), then
\(a\mathcal{U}=\ran(ad)\), so \(F_a(\mathcal{U})\) is indeed affiliated
with \(\mathscr{M}\) and contained in \(\mathcal{V}\).

Conversely, let \(\mathcal{W}=\ran b\subseteq \mathcal{V}\), with \(b\in \mathscr{M}\).
Douglas factorization gives \(d\in \mathscr{M}\) with \(b=ad\).
Put \(c=pd\in \mathscr{M}\). Then \(ac=b\) and \(\ran c\subseteq p\mathcal{H}\),
so injectivity of \(a_0\) gives
\[
 a_0^{-1}(\mathcal{W})=\{\xi\in p\mathcal{H}:a\xi\in \mathcal{W}\}=\ran c.
\]
Moreover, \((cc^*)^{1/2}\in p\mathscr{M}p\) has the same range as
\(c\). Hence \(a_0^{-1}(\mathcal{W})\in\Aff(p\mathscr{M}p)\).
Thus \(F_a\) and \(\mathcal{W}\mapsto a_0^{-1}(\mathcal{W})\) are mutually
inverse order isomorphisms, and therefore lattice isomorphisms.

The second isomorphism sends each range in \(p\mathcal{H}\) to the
same subspace viewed in \(\mathcal{H}\). Indeed, if
\(\mathcal{W}=\ran b\subseteq p\mathcal{H}\), then \(pb=b\), and its positive
generator \((bb^*)^{1/2}\) belongs to \(p\mathscr{M}p\). This proves
that the two collections of subspaces coincide under this
identification.
\end{proof}

\medskip
\noindent\textbf{Complements relative to the interval.}
Let \(L=\Aff(\mathscr{M})\) and \(L_{\mathcal{V}}=[0,\mathcal{V}]_L\). Although \(L_{\mathcal{V}}\)
uses the same join and meet as \(L\), its greatest element
is \(\mathcal{V}\), whereas the greatest element of \(L\) is \(\mathcal{H}\).
Consequently, a complement of \(\mathcal{W}\) \emph{in \(L_{\mathcal{V}}\)} is
an affiliated subspace \(\mathcal{Y}\subseteq \mathcal{V}\) satisfying
\[
 \mathcal{W}\cap \mathcal{Y}=\{0\},\qquad \mathcal{W}+\mathcal{Y}=\mathcal{V}.
\]
A complement of \(\mathcal{W}\) \emph{in \(L\)} must instead satisfy
\(\mathcal{W}+\mathcal{Y}=\mathcal{H}\), as well as \(\mathcal{W}\cap \mathcal{Y}=\{0\}\).
In particular, \(\mathcal{V}\) is always complemented in \(L_{\mathcal{V}}\),
with complement \(\{0\}\), even when \(\mathcal{V}\) is not closed
in \(\mathcal{H}\). Theorem~\ref{thm:complemented} characterizes
complementation in the full lattice \(L\); its criterion
cannot be applied to relative complements in \(L_{\mathcal{V}}\) using
the ambient topology of \(\mathcal{H}\).

\medskip
\noindent\textbf{Closure computed inside the interval.}
For \(\mathcal{W}\in L_{\mathcal{V}}\), define its intrinsic interval closure by
\[
 c_{L_{\mathcal{V}}}(\mathcal{W})
 =\min\{\mathcal{Z}\in L_{\mathcal{V}}:\mathcal{W}\subseteq \mathcal{Z},
                     \ \mathcal{Z}\text{ is complemented in }L_{\mathcal{V}}\}.
\]
This minimum exists: transport
Corollary~\ref{cor:closure} for \(\Aff(p\mathscr{M}p)\) through
the isomorphism \(F_a\) in the proof. More explicitly,
with \(a_0=a|_{p\mathcal{H}}\),
\[
 \Comp(L_{\mathcal{V}})=\{a(q\mathcal{H}):q\in(p\mathscr{M}p)_{\mathrm{proj}}\},
 \qquad
 c_{L_{\mathcal{V}}}(\mathcal{W})=a\left(\overline{a_0^{-1}(\mathcal{W})}^{\,p\mathcal{H}}\right).
\]
The superscript \(p\mathcal{H}\) means that the closure is taken in
the Hilbert space \(p\mathcal{H}\). In words, first pull \(\mathcal{W}\) back
to \(p\mathcal{H}\), take its Hilbert-space closure there, and then
apply \(a\). The result lies in \(\mathcal{V}\); the formula does
not instruct us to take the Hilbert-space closure of
\(\mathcal{W}\) itself. Although a generator \(a\) is used to write
the formula, its value is independent of that choice,
because it is the least element specified above.

The distinction is already visible at the greatest element
of the interval:
\[
 c_{L_{\mathcal{V}}}(\mathcal{V})=\mathcal{V},
 \qquad
 c_L(\mathcal{V})=\overline{\mathcal{V}}=p\mathcal{H}.
\]
If \(\mathcal{V}\) is not closed, these are different, and
\(\overline{\mathcal{V}}\) is not even an element of \(L_{\mathcal{V}}\).
Thus Proposition~\ref{prop:interval} asserts that the two
lower intervals are \emph{isomorphic as lattices}; it does
not assert that their greatest elements are equal as
subspaces of \(\mathcal{H}\). Under \(F_a\), the greatest element
\(p\mathcal{H}\) of \(\Aff(p\mathscr{M}p)\) is sent to the greatest element
\(\mathcal{V}\) of \(L_{\mathcal{V}}\). Relative complements and the resulting
intrinsic closure are preserved by this isomorphism,
which is entirely consistent with \(\mathcal{V}\) being nonclosed
in the ambient Hilbert space.

\subsection{The lattice center}

Recall Definition~\ref{def:lattice_center}: \(z\in L\) is central if
there is a complement \(w\in L\) for which the map
\[
 x\longmapsto(x\wedge z,x\wedge w)
\]
is a lattice isomorphism \(L\to[0,z]\times[0,w]\), with
inverse \((u,v)\mapsto u\vee v\).

\begin{proposition}\label{prop:center}
The lattice center \(\operatorname{Cen}(\Aff(\mathscr{M}))\) is
\(\{z\mathcal{H}:z\in\PP{Z(\mathscr{M})}\}\). In particular, factorhood is
detectable from the lattice.
\end{proposition}
\begin{proof}
A central projection \(z\) commutes with every \(a\in \mathscr{M}\);
each \(\ran a\) splits into its \(z\) and \(1-z\) parts,
which proves one direction.

For the converse, a lattice product decomposition gives
complementary affiliated subspaces \(\mathcal{V},\mathcal{W}\). The bounded
idempotent \(e\in \mathscr{M}\) constructed in the proof of
Theorem~\ref{thm:complemented} sends every affiliated subspace
into itself. In particular, it leaves both \(q\mathcal{H}\) and
\((1-q)\mathcal{H}\) invariant for every \(q\in\PP{\mathscr{M}}\).
Hence it commutes with all projections of \(\mathscr{M}\), and therefore
with \(\mathscr{M}\). A central idempotent in a \(C^*\)-algebra is a
projection, proving the assertion.
\end{proof}

\section{Structural properties visible in the lattice}\label{sec:structure}

\subsection{Commutativity}

\begin{proposition}\label{prop:abelian}
\(\Aff(\mathscr{M})\) is distributive if and only if \(\mathscr{M}\) is abelian.
\end{proposition}
\begin{proof}
If \(\mathscr{M}\) is abelian, positive generators can be treated as
bounded nonnegative functions. Douglas reduces range inclusion to
\[
 \ran f\subseteq\ran g
 \quad\Longleftrightarrow\quad f\leq \kappa g\text{ for some }\kappa>0.
\]
Modulo mutual scalar domination, join and meet are represented
by \(\max(f,g)\) and \(\min(f,g)\). These operations are
distributive.

Conversely, Lemma~\ref{lem:boolean_core} shows that the complemented
elements of a bounded distributive lattice form a Boolean sublattice. Thus the recovered projection
lattice is Boolean. For any two projections \(p,q\), distributivity
gives
\[
 p=(p\wedge q)\vee(p\wedge(1-q)),
\]
so \(p\) commutes with \(q\). Spectral approximation then
shows that \(\mathscr{M}\) is abelian.
\end{proof}

\subsection{Finiteness versus finite-dimensionality}

A projection \(p\in\mathscr{M}\) is \emph{finite} if
\(v^*v=p\) and \(vv^*\leq p\), for \(v\in\mathscr{M}\), imply
\(vv^*=p\). The algebra \(\mathscr{M}\) is finite when its identity
is finite. We use the standard finite/properly infinite central
decomposition \cite[III.1.4.1]{Blackadar}.
A projection is \emph{properly infinite} if it contains two
orthogonal subprojections, each equivalent to itself; an algebra
is properly infinite when its identity has this property.

\begin{theorem}\label{thm:finiteness}
For a von Neumann algebra \(\mathscr{M}\), the following are equivalent:
\begin{enumerate}[label=(\roman*),leftmargin=*]
\item \(\mathscr{M}\) is finite in the von Neumann algebra sense;
\item \(c_L(\mathcal{V}\wedge \mathcal{W})=c_L(\mathcal{V})\wedge c_L(\mathcal{W})\) for all
      \(\mathcal{V},\mathcal{W}\in L=\Aff(\mathscr{M})\);
\item the intersection of every pair of dense affiliated
      subspaces is dense.
\end{enumerate}
\end{theorem}
\begin{proof}
Assume \(\mathscr{M}\) is finite and let \(\tau:\mathscr{M}\to Z(\mathscr{M})\) be its faithful
normal center-valued trace \cite[III.2.5.7]{Blackadar}. Choose positive generators \(a,b\) for
\(\mathcal{V},\mathcal{W}\), and spectral projections
\[
 e_n=1_{[1/n,\infty)}(a),\qquad
 f_n=1_{[1/n,\infty)}(b).
\]
Then \(e_n\uparrow p=R(a)\), \(f_n\uparrow q=R(b)\), and
\(e_n\mathcal{H}\subseteq \mathcal{V}\), \(f_n\mathcal{H}\subseteq \mathcal{W}\).
Put \(h=\bigvee_n(e_n\wedge f_n)\) in the projection lattice.
The projection dimension identity, obtained by applying \(\tau\)
to \((e\vee f)-e\sim f-(e\wedge f)\)
\cite[III.1.1.3]{Blackadar},
\[
 \tau(e_n\wedge f_n)+\tau(e_n\vee f_n)=\tau(e_n)+\tau(f_n)
\]
and normality, together with
\(\bigvee_n(e_n\vee f_n)=p\vee q\), give
\[
 \tau(h)=\tau(p)+\tau(q)-\tau(p\vee q)=\tau(p\wedge q).
\]
As \(h\leq p\wedge q\), faithfulness implies \(h=p\wedge q\).
Thus \(\mathcal{V}\cap \mathcal{W}\) is dense in \((p\wedge q)\mathcal{H}\), proving (ii).
Condition (ii) immediately implies (iii).

If \(\mathscr{M}\) is not finite, its finite/properly infinite central
decomposition contains a nonzero properly infinite summand \(z\mathscr{M}\).
Apply \GN, Theorem~8.2, to \(z\mathscr{M}\): there are closed positive
self-adjoint affiliated operators with dense domains \(\mathcal{V}_0,\mathcal{W}_0\)
in \(z\mathcal{H}\) and \(\mathcal{V}_0\cap \mathcal{W}_0=0\).
Self-adjointness entails a dense domain also under
the generalized adjoint in \GN: \(T=T^*\) is closed,
and Proposition~2.15 of that paper makes \(T^*=T\)
densely defined.
By \GN, Theorem~5.3, both domains are affiliated subspaces.
The ranges
\[
 \mathcal{V}=\mathcal{V}_0\oplus(1-z)\mathcal{H},\qquad \mathcal{W}=\mathcal{W}_0\oplus(1-z)\mathcal{H}
\]
are dense affiliated subspaces of \(\mathcal{H}\), while
\(\mathcal{V}\cap \mathcal{W}=(1-z)\mathcal{H}\) is not dense. Hence (iii) fails.
\end{proof}

Finiteness here is distinct from finite-dimensionality. For example,
diffuse abelian algebras and type \(\mathrm{II}_1\) algebras are finite,
but their range lattices are incomplete by Theorem~\ref{thm:complete}.

\subsection{Atoms}

We use the notions of atom, atomicity, and atomisticity from
Definition~\ref{def:atoms}.

\begin{proposition}\label{prop:atoms}
The atoms of \(\Aff(\mathscr{M})\) are precisely the ranges of minimal
projections in \(\mathscr{M}\).
\end{proposition}
\begin{proof}
If \(\mathcal{V}=\ran a\ne0\) with \(a\geq0\), some nonzero spectral
projection \(p=1_{[\varepsilon,\infty)}(a)\) satisfies \(p\mathcal{H}\subseteq \mathcal{V}\).
If \(\mathcal{V}\) is an atom, \(\mathcal{V}=p\mathcal{H}\) and \(p\) is minimal.
Conversely, if \(p\) is minimal and \(0\ne\ran b\subseteq p\mathcal{H}\),
then \(bb^*\in p\mathscr{M}p=\C p\), so \(\ran b=p\mathcal{H}\).
\end{proof}

\begin{proposition}[Atomicity and atomisticity]\label{prop:atomistic}
The lattice \(\Aff(\mathscr{M})\) is atomic if and only if
\(\mathscr{M}\) is atomic, meaning that every nonzero projection
majorizes a minimal projection. It is atomistic if and only if
\(\mathscr{M}\) is a finite direct sum of type~I factors
\(\mathscr{B}(\mathcal{K}_j)\); the Hilbert spaces
\(\mathcal{K}_j\) may be infinite-dimensional.
\end{proposition}
\begin{proof}
If \(\mathscr{M}\) is atomic, every nonzero positive range contains
a nonzero spectral-projection range, and hence a minimal-projection
range. The converse follows by applying atomicity of the lattice
to each nonzero projection range and using Proposition~\ref{prop:atoms}.

For a finite direct sum of type~I factors, representation independence
allows us to use \(\bigoplus_{j=1}^r\mathcal{K}_j\). Every affiliated
subspace is the sum of its coordinate subspaces, and its vectors
belong to finite sums of one-dimensional coordinate subspaces.
Consequently it is the least upper bound in the range lattice of
the atoms it contains.

Conversely, atomisticity implies atomicity, so the structure theorem
for atomic von Neumann algebras applies. Indeed, a maximal orthogonal
family of minimal projections has supremum \(1\), since any nonzero
complementary projection would contain another minimal projection.
The structure theorem gives
\(\mathscr{M}\cong\prod_{j\in I}\mathscr{B}(\mathcal{K}_j)\)
\cite[IV.2.2.1]{Blackadar}. If \(I\) is infinite, choose distinct central atoms
\(z_n\), put \(z=\bigvee_nz_n\), and define
\[
 a=(1-z)+\sum_{n\geq1}2^{-n}z_n.
\]
This central positive operator has dense proper range. Properness
follows by choosing unit vectors \(\xi_n\in z_n\mathcal{H}\):
\(\sum_n2^{-n}\xi_n\) cannot be in its range, since a preimage
would have \(z_n\)-component \(\xi_n\) for every \(n\).
Every minimal projection lies under one central atom, on which
\(a\) is a nonzero scalar. Its range therefore contains every
atom of \(\Aff(\mathscr{M})\). The greatest element cannot then
be the supremum of its atoms, a contradiction.
\end{proof}

\subsection{Central products and uniform bounds}

For two algebras,
\[
 \Aff(\mathscr{M}\oplus \mathscr{N})\cong\Aff(\mathscr{M})\times\Aff(\mathscr{N}).
\]
This assertion must not be extended to arbitrary infinite products.
For \(\mathscr{M}=\ell^\infty(\N)\) on \(\mathcal{H}=\ell^2(\N)\), let
\(a=\operatorname{diag}(2^{-n})\). Every coordinate range of
\(a\) equals the corresponding coordinate range of \(1\), but
\(\ran (a)\ne \mathcal{H}\). Indeed,
\[
 \ran (a)=\left\{\xi\in\ell^2:
           \sum_{n\geq1}4^n|\xi_n|^2<\infty\right\}.
\]
The product of the two-element lattices \(\Aff(\C)\) is
Boolean and complete, whereas \(\Aff(\ell^\infty)\) is neither
complemented nor complete. A family of coordinatewise
factorizations does not supply the uniform bound required
for an element of the von Neumann product algebra.

\section{Completeness and exact recognition in finite height}
\label{sec:complete}

Here \emph{complemented}, \emph{complete}, and \emph{finite height}
have the meanings in Definitions~\ref{def:complemented_lattice},
\ref{def:complete_lattice}, and~\ref{def:height}, respectively.
In particular, completeness concerns all subsets of the lattice,
while height counts strict steps in chains. The increasing-sequence
condition below is the weaker condition discussed in
Subsection~\ref{subsec:lattice_completeness}.

\Needspace{12\baselineskip}
\begin{theorem}\label{thm:complete}
For a nonzero von Neumann algebra \(\mathscr{M}\), the following are equivalent:
\begin{enumerate}[label=(\roman*),leftmargin=*]
\item \(\mathscr{M}\) is finite-dimensional as a complex algebra;
\item \(\Aff(\mathscr{M})\) is complemented;
\item \(\Aff(\mathscr{M})\) is complete;
\item every increasing sequence in \(\Aff(\mathscr{M})\) has a supremum;
\item \(\Aff(\mathscr{M})\) has finite height.
\end{enumerate}
\end{theorem}
\begin{proof}
If \(\mathscr{M}\cong\bigoplus_{j=1}^r\mathbb{M}_{n_j}(\C)\), every element of
\(\mathscr{M}\) has closed range, in every faithful normal representation.
Representation independence gives
\begin{equation}\label{eq:finitedim}
 \Aff(\mathscr{M})\cong\prod_{j=1}^r\Sub(\C^{n_j}).
\end{equation}
The latter lattice is complete and complemented and has height
\(\sum_j n_j\), with height measured as in Definition~\ref{def:height}.

Suppose now that \(\mathscr{M}\) is infinite-dimensional. It contains
countably many nonzero pairwise orthogonal projections \(q_n\).
Indeed, \(1\) cannot be a finite sum of minimal projections:
the resulting matrix corners would each have dimension at most one,
making \(\mathscr{M}\) finite-dimensional. Starting with \(1\), split
a projection that is not a finite sum of minimal projections into
two nonzero orthogonal parts. At least one part still has that
property; retain it and set the other part aside. Repetition gives
the required orthogonal sequence.
Put \(p_n=\sum_{j=1}^nq_j\) and \(p=\bigvee_nq_n\).
The \(p_n\mathcal{H}\) give an infinite strictly increasing chain.
Also \(a=\sum_{n\geq1}2^{-n}q_n\) has nonclosed range:
it is not bounded below on \(p\mathcal{H}=\nul(a)^\perp\).
Thus (ii) and (v) fail.

We show that the increasing sequence \(p_n\mathcal{H}\) has no supremum
in \(\Aff(\mathscr{M})\). For every sequence \(d=(d_n)\) with
\(0<d_n\leq1\), define
\[
 a_d=\sum_{n\geq1}d_nq_n\in p\mathscr{M}p
 \quad\text{(strong operator convergence)}.
\]
Each \(\ran a_d\) contains every \(p_n\mathcal{H}\), and
\begin{equation}\label{eq:intersectionweights}
 \bigcap_{0<d_n\leq1}\ran a_d
       =\mathcal{D}:=\bigcup_{n\geq1}p_n\mathcal{H}.
\end{equation}
To verify this, finite-support vectors belong to every range.
If \(\xi\in p\mathcal{H}\) has infinitely many nonzero components \(q_n\xi\),
choose \(d_n=\min(1,\|q_n\xi\|)\) on these components and any
positive values on the others. Then
\(\sum_n\|q_n\xi\|^2/d_n^2=\infty\), so \(\xi\notin\ran a_d\).

A least upper bound \(\mathcal{U}\) would therefore satisfy
\(\mathcal{D}\subseteq \mathcal{U}\subseteq \mathcal{D}\), hence \(\mathcal{U}=\mathcal{D}\).
But \(\mathcal{D}\) is not an operator range. If \(\mathcal{D}=\ran b\) for
\(b\in \mathscr{B}(\mathcal{H})\), the closed linear subspaces
\(b^{-1}(p_n\mathcal{H})\) would cover \(\mathcal{H}\).
Baire's theorem forces one of them to be all of \(\mathcal{H}\),
contradicting \(\mathcal{D}\not\subseteq p_n\mathcal{H}\).
Thus (iv), and consequently (iii), fail.
\end{proof}

\begin{corollary}[Complete and finite-height recognition]
\label{cor:finite_recognition}
If \(L\) is a nontrivial complete lattice, or a nontrivial
lattice of finite height, then
\[
 L\cong\Aff(\mathscr{M})\text{ for some }\mathscr{M}
 \quad\Longleftrightarrow\quad
 L\cong\prod_{j=1}^r\Sub(\C^{n_j})
\]
for some finite list of positive integers \(n_1,\ldots,n_r\).
Such an \(\mathscr{M}\) is \(\bigoplus_j\mathbb{M}_{n_j}(\C)\).
A nontrivial finite lattice is realizable if and only if it is
Boolean.
\end{corollary}
\begin{proof}
Theorem~\ref{thm:complete} and \eqref{eq:finitedim} prove
the first assertion. If a block has \(n_j\geq2\), it has
infinitely many one-dimensional subspaces, so a finite
realizable lattice has only \(n_j=1\) blocks.
Conversely, a finite Boolean lattice with \(r\) atoms is
\(\Aff(\C^r)\).
\end{proof}

These are conditions on lattice isomorphism types, not just on
cardinality. For example, in height two the complex factor
lattice has continuum many atoms, while in height at least
three projective incidence contains field information.
Boundedness, modularity, and complementedness alone do not
force complex coordinatization. Nor can a complete
infinite-dimensional algebraic subspace lattice be a range
lattice of a von Neumann algebra.

\begin{proposition}[A cardinality obstruction]\label{prop:cardinality}
Every nontrivial realizable lattice is either finite Boolean or has
cardinality at least \(2^{\aleph_0}\). In particular, no countably
infinite lattice is realizable.
\end{proposition}
\begin{proof}
If \(\mathscr{M}\) is finite-dimensional and nonabelian, a matrix
summand of size at least two contributes continuum many
one-dimensional subspaces. If it is finite-dimensional and abelian,
its range lattice is finite Boolean.

Suppose that \(\mathscr{M}\) is infinite-dimensional and choose
nonzero pairwise orthogonal projections \(q_n\), \(n\geq1\).
For \(t>0\), set
\[
 a_t=\sum_{n\geq1}2^{-nt}q_n,\qquad
 \mathcal{V}_t=\ran a_t.
\]
The series converges in norm. If \(0<s<t\), bounded factorization
gives \(\mathcal{V}_t\subseteq\mathcal{V}_s\). Choose unit vectors
\(\xi_n\in q_n\mathcal{H}\). Then
\[
 \eta_t=\sum_{n\geq1}2^{-nt}\xi_n
       =a_s\left(\sum_{n\geq1}2^{-n(t-s)}\xi_n\right)
       \in\mathcal{V}_s.
\]
If \(a_t\xi=\eta_t\), then \(q_n\xi=\xi_n\) for every \(n\),
which contradicts \(\sum_n\|q_n\xi\|^2\leq\|\xi\|^2\).
Thus \(\mathcal{V}_t\subsetneq\mathcal{V}_s\), producing a chain
of cardinality \(2^{\aleph_0}\).
\end{proof}

\begin{example}[Finite lattices and finite-dimensional algebras]
\label{ex:finite_lattices}
For \(r\geq1\), the Boolean lattice
\(\mathcal{P}(\{1,\ldots,r\})\) is realized by \(\mathbb{C}^r\).
More generally,
\[
 \prod_{j=1}^r\Sub(\mathbb{C}^{n_j})
 \cong
 \Aff\left(\bigoplus_{j=1}^r\mathbb{M}_{n_j}(\mathbb{C})\right).
\]
By contrast, every finite non-Boolean lattice is nonrealizable.
This excludes both the three-element chain and the five-element
diamond consisting of a bottom, a top, and three incomparable
atoms. The diamond is modular, complemented, and of height two;
it is also \(\Sub(\mathbb{F}_2^2)\), where \(\mathbb{F}_2\)
is the two-element field. These properties therefore
do not suffice for realization over a complex von Neumann algebra.
\end{example}

\begin{example}[The exact height-two alternatives]\label{ex:height_two}
For a cardinal \(\kappa\geq2\), let \(D_\kappa\) have a bottom,
a top, and \(\kappa\) incomparable atoms, with distinct atoms
having meet zero and join one. It is a complete modular lattice
of height two. Corollary~\ref{cor:finite_recognition} gives
\[
 D_\kappa\text{ is realizable}
 \quad\Longleftrightarrow\quad
 \kappa=2\ \text{or}\ \kappa=2^{\aleph_0}.
\]
The realizing algebras are respectively \(\mathbb{C}^2\) and
\(\mathbb{M}_2(\mathbb{C})\). Indeed, the sum of the matrix sizes
in a finite-dimensional realization must be two.
In particular, \(\Sub(\mathbb{R}^2)\) is abstractly realizable:
a bijection between its lines and the lines of \(\mathbb{C}^2\)
extends to a lattice isomorphism. Thus the field appearing in
one description of a height-two lattice need not be determined
by its abstract order.
\end{example}

\begin{example}[Infinite lattices excluded by completeness]
\label{ex:complete_obstructions}
The following lattices cannot be affiliated-subspace lattices:
\begin{enumerate}[label=(\roman*),leftmargin=*]
\item The power-set lattice \(\mathcal{P}(\mathbb{N})\).
      More generally, every infinite Boolean algebra is excluded:
      complementation forces finite-dimensionality of a realization,
      and distributivity then forces a finite-dimensional abelian
      algebra, whose range lattice is finite.
\item The lattice \(\Sub(\mathcal{E})\) of all algebraic subspaces
      of an infinite-dimensional complex vector space \(\mathcal{E}\).
      It is complete and has infinite height.
\item The lattice of all closed subspaces of an infinite-dimensional
      Hilbert space, with closed linear span as join. It too is
      complete and has infinite height.
\item The projection lattice of a type \(\mathrm{II}_1\) factor.
      This lattice is complete, complemented, and modular, but it
      has infinite height. Modularity follows from the projection
      dimension identity and faithfulness of the normal trace
      \cite[III.1.1.3 and III.2.5.7]{Blackadar}; see also \cite{KR2}.
      Indeed, let \(\tau\) be the faithful normal tracial state and,
      for \(p\leq r\), put
      \(u=p\vee(q\wedge r)\) and \(v=(p\vee q)\wedge r\).
      Then \(u\leq v\), and the dimension identity gives
      \[
       \tau(u)=\tau(p)+\tau(q)+\tau(r)
          -\tau(p\wedge q)-\tau(q\vee r)=\tau(v).
      \]
      Faithfulness applied to \(v-u\) gives \(u=v\).
      Completeness and height already exclude realization.
\end{enumerate}
In cases (ii)--(iv), Theorem~\ref{thm:complete} is the obstruction:
a complete realizable lattice necessarily has finite height.
\end{example}

\begin{example}[Chains]
The only nontrivial realizable chain is the two-element lattice
\(\Aff(\mathbb{C})\). Indeed, comparable projections \(p\) and
\(1-p\) force \(p=0\) or \(p=1\). A von Neumann algebra whose
projection lattice is a chain therefore has no other projections,
and spectral approximation gives \(\mathscr{M}=\mathbb{C}1\).
\end{example}

\section{Jordan invariance and the original functor}\label{sec:jordan}

A Jordan \(*\)-isomorphism \(J:\mathscr{M}\to \mathscr{N}\) means a complex-linear
bijection preserving the adjoint and the Jordan product
\(a\circ b=(ab+ba)/2\).
Such a map is unital and preserves positive elements and order
in both directions. It is normal: the order isomorphism on
self-adjoint parts preserves bounded increasing suprema.

\begin{proposition}[Jordan transport]\label{prop:jordan}
Every Jordan \(*\)-isomorphism \(J:\mathscr{M}\to \mathscr{N}\) induces a lattice
isomorphism
\begin{equation}\label{eq:jordantransport}
 J_s(\ran a)=\ran\bigl(J(aa^*)^{1/2}\bigr).
\end{equation}
Equivalently, for a positive generator \(a\),
\[
 J_s(\ran a)=\ran J(a).
\]
\end{proposition}
\begin{proof}
Since \(J\) preserves the positive order and positive scalar
multiplication in both directions, \([a]\mapsto[J(a)]\)
is an order isomorphism \(\mathfrak{D}(\mathscr{M})\to\mathfrak{D}(\mathscr{N})\).
Proposition~\ref{prop:cone} proves \eqref{eq:jordantransport}.
For \(a\geq0\), \(J(a^2)=J(a)^2\), which gives the
alternative formula.
\end{proof}

For a \(*\)-isomorphism this is precisely
\(\Phi_{\mathrm{aff}}^s\) in \eqref{eq:functor}.
For an anti-isomorphism, positive generators are indispensable.
For example, \(a=e_{11}\) and \(b=e_{12}\) have the same
range in \(\C^2\), while their transposes have different
ranges. Thus the formula \(\ran a\mapsto\ran J(a)\)
on arbitrary generators is not valid for anti-isomorphisms.

\begin{corollary}\label{cor:opposite}
\(\Aff(\mathscr{M})\cong\Aff(\mathscr{M}^{\op})\) for every \(\mathscr{M}\).
\end{corollary}
\begin{proof}
The identity map on the underlying vector space, regarded as
a map to the opposite algebra, is a Jordan \(*\)-isomorphism.
\end{proof}

This extension to Jordan \(*\)-isomorphisms does not claim an
extension of the paper's functor to all Jordan homomorphisms.
The preceding proof uses an order isomorphism and its inverse.

\begin{proposition}[Faithfulness and conservativity]\label{prop:functor}
For a unital normal \(*\)-homomorphism \(\Phi:\mathscr{M}\to \mathscr{N}\):
\begin{enumerate}[label=(\roman*),leftmargin=*]
\item \(\Phi_{\mathrm{aff}}^s\) is injective if and only if \(\Phi\)
      is injective; in that case it is an order embedding;
\item \(\Phi_{\mathrm{aff}}^s\) is surjective if and only if \(\Phi\)
      is surjective;
\item if \(\Phi_{\mathrm{aff}}^s=\Psi_{\mathrm{aff}}^s\), then
      \(\Phi=\Psi\).
\end{enumerate}
Consequently the functor is faithful and reflects isomorphisms,
but is not full: distinct algebra morphisms induce distinct lattice
maps, a morphism inducing a lattice isomorphism is an algebra
isomorphism, and some lattice maps are not induced by algebra morphisms.
\end{proposition}
\begin{proof}
A faithful \(*\)-homomorphism reflects the positive order,
so it reflects the inequalities in \eqref{eq:douglas}.
This proves the forward assertion in (i).
If \(\Phi\) is not injective, its ultraweakly closed kernel
contains a nonzero central projection \(z\); then
\(\Phi_{\mathrm{aff}}^s(z\mathcal{H})=\{0\}_{\mathcal{K}}\).

Surjectivity of \(\Phi\) plainly implies surjectivity of its
range map. Conversely, if the range map is onto and
\(q\in\PP{\mathscr{N}}\), choose \(a\in \mathscr{M}\) with
\(\ran\Phi(a)=q\mathcal{K}\). Normality and \GN, Lemma~2.22, give
\[
 q=R(\Phi(a))=\Phi(R(a)).
\]
The normal image \(\Phi(\mathscr{M})\) is a von Neumann subalgebra
containing every projection of \(\mathscr{N}\), so it equals \(\mathscr{N}\).

For (iii), equality of the range maps implies
\(\Phi(p)\mathcal{K}=\Psi(p)\mathcal{K}\) for every projection \(p\).
The two orthogonal projections are therefore equal.
Spectral approximation proves equality on all of \(\mathscr{M}\).
Nonfullness follows already from
Example~\ref{ex:similarity}, since maps induced by
\(*\)-isomorphisms preserve orthogonality.
\end{proof}

There is no contradiction between this proposition and
Corollary~\ref{cor:opposite}: reflecting isomorphisms concerns
a lattice map already known to come from a specified
\(*\)-homomorphism, not an arbitrary abstract lattice map.

\subsection{Real and complex isomorphisms}

A \emph{real algebra isomorphism} is an additive, real-linear,
multiplicative bijection; it need not preserve the adjoint.
A \emph{real \(*\)-isomorphism} additionally preserves the adjoint.
The following conversion will be used for both map classification
and reconstruction of isomorphism classes.

\begin{lemma}\label{lem:realjordan}
A real \(*\)-isomorphism \(\psi:\mathscr{M}\to \mathscr{N}\) yields a
complex-linear normal Jordan \(*\)-isomorphism.
\end{lemma}
\begin{proof}
The element \(u=\psi(i1)\) is central, satisfies \(u^2=-1\)
and \(u^*=-u\), and
\[
 q=\frac{1-iu}{2}
\]
is a central projection in \(\mathscr{N}\).
Put \(e=\psi^{-1}(q)\). The restriction
\(\psi:e\mathscr{M}\to q\mathscr{N}\) is complex-linear, whereas
\(\psi:(1-e)\mathscr{M}\to(1-q)\mathscr{N}\) is conjugate-linear. Set
\[
 J(a)=q\psi(a)+(1-q)\psi(a^*).
\]
On the corresponding central summands of \(\mathscr{M}\) and \(\mathscr{N}\),
the first component is a complex-linear \(*\)-isomorphism,
and the second a complex-linear \(*\)-anti-isomorphism.
Thus \(J\) is a Jordan \(*\)-isomorphism. Its order
isomorphism on self-adjoint parts proves normality.
\end{proof}

\section{Individual lattice isomorphisms and bounded algebra maps}
\label{sec:range_maps_strengthened}\label{sec:maps}

The additional nonclosed ranges impose a boundedness condition that is
absent from the projection lattice alone. We prove this for von Neumann
algebras without finite type~I direct summands. Here this means that there
is no nonzero direct summand of type~\(\mathrm{I}_n\) for any finite
\(n\); it does not merely exclude finite-dimensional direct summands.

\subsection{Auxiliary measurable-operator algebras and generation}

We use the auxiliary classes from \cite[Definitions~5.9--5.10]{GN}.
A closed, densely defined MvN-affiliated operator \(T\) is
\emph{measurable} if \(1_{(c,\infty)}(|T|)\) is a finite
projection for some \(c>0\). It is \emph{locally measurable}
if there are central projections \(z_n\uparrow1\) and projections
\(e_n\uparrow1\) with \(e_n\mathcal H\subseteq\dom T\)
such that \(z_n(1-e_n)\) is finite for every \(n\).
Write \(\mathcal S(\mathscr M)\) and \(\mathcal L(\mathscr M)\)
for these classes. The latter is denoted by
\(\operatorname{LS}(\mathscr M)\) in \cite{Mori2020}.
These auxiliary algebras differ from the full set
\(\mathscr M_{\mathrm{aff}}\) of affiliated operators.
If \(\mathscr M\) is finite, then
\(\mathcal L(\mathscr M)=\mathcal S(\mathscr M)\).
In these auxiliary algebras the ring sum and product mean the
\emph{strong} sum and product, namely the closures of the corresponding
natural-domain operations. These operations are defined for every pair
of locally measurable operators; see \cite[Section~2.2]{Mori2020}.
When a natural-domain operation is used in a domain argument below,
its domain is specified explicitly.

We first recall the exact generation result needed for uniqueness.
For a subset of a lattice, the sublattice it generates consists of the
values of finite expressions in its elements using binary joins and
meets. No infinite joins are included in this definition.

\begin{theorem}[Nordgren's generation theorem]
\label{thm:nordgren_generation}
The lattice \(\Aff(\mathscr{M})\) is generated by its closed elements
if and only if \(\mathscr{M}\) has no infinite-dimensional abelian
direct summand.
\end{theorem}

This is \cite[Theorem~3.4, p.~66]{Nordgren1983}; its operator ranges
are the actual ranges used in the present paper. In particular, the
hypothesis holds when \(\mathscr{M}\) has no finite type~I direct
summands. It follows that two lattice homomorphisms defined on
\(\Aff(\mathscr{M})\) and agreeing on all closed affiliated subspaces
agree everywhere.

The following form of Nordgren's graph construction illustrates why
finite lattice operations recover nonclosed ranges
\cite[Theorem~2.1, p.~64]{Nordgren1983}.

\begin{lemma}[A graph construction]\label{lem:range_graph_construction}
Let \(b\in\mathscr{M}_+\), put \(r=R(b)\), and suppose
\(r\precsim1-r\). Choose a partial isometry \(v\in\mathscr{M}\)
with \(v^*v=r\) and \(vv^*=q\leq1-r\). Then
\(\mathcal{G}=\ran(b+v)\) is closed and
\[
 \ran b=(\mathcal{G}+q\mathcal{H})\cap r\mathcal{H}.
\]
Thus \(\ran b\) is obtained from three closed affiliated subspaces
by one join and one meet.
\end{lemma}
\begin{proof}
Since \(b=br=rb\), the ranges of \(b\) and \(v\) are orthogonal.
Consequently
\[
 (b+v)^*(b+v)=b^2+r\geq r,
 \qquad b+v=(b+v)r.
\]
The restriction of \(b+v\) to \(r\mathcal{H}\) is bounded below,
so its range is closed. A vector in \(\mathcal{G}+q\mathcal{H}\)
has the form \(b\xi+v\xi+\eta\), with
\(\xi\in r\mathcal{H}\) and \(\eta\in q\mathcal{H}\).
It belongs to \(r\mathcal{H}\) exactly when \(v\xi+\eta=0\),
which gives the claimed intersection.
\end{proof}

\subsection{Bounded idempotents and actual complementary ranges}

The next lemma is the point at which the full range lattice supplies
information unavailable from projection joins alone.

\begin{lemma}[Boundedness of measurable idempotents]
\label{lem:bounded_idempotent}
Let \(T\in\mathcal{L}(\mathscr{M})\) be an idempotent for the
strong product, and put
\[
 p=R(T),\qquad q=R(1-T).
\]
Then \(T\in\mathscr{M}\) if and only if
\[
 p\mathcal{H}\cap q\mathcal{H}=\{0\},
 \qquad p\mathcal{H}+q\mathcal{H}=\mathcal{H}.
\]
\end{lemma}
\begin{proof}
If \(T\) is bounded, its strong-product idempotence is ordinary
idempotence. Its range and the range of \(1-T\) are closed,
and they are complementary subspaces, proving one implication.

Conversely, suppose the displayed conditions hold. Define
\(d(\xi+\eta)=\xi\) for \(\xi\in p\mathcal H\) and
\(\eta\in q\mathcal H\). Since both summands are closed,
this everywhere-defined idempotent is bounded by the closed graph theorem.
It belongs to \(\mathscr{M}\): every unitary in \(\mathscr{M}'\)
leaves both summands invariant, and uniqueness of the decomposition
implies that it commutes with \(d\).

The natural operator \(1-T\) is closed on \(\dom T\), because
it is a bounded perturbation of the closed operator \(-T\).
It therefore already equals the strong difference denoted by
\(1-T\) in \(\mathcal{L}(\mathscr{M})\).
For every \(\xi\in\dom T\),
\[
 \xi=T\xi+(1-T)\xi,
 \qquad T\xi\in p\mathcal{H},\quad (1-T)\xi\in q\mathcal{H}.
\]
Uniqueness of the complementary decomposition gives \(T\xi=d\xi\).
Thus \(T\subseteq d\). The domain of \(T\) is dense and \(d\)
is bounded, so the graph of this restriction is dense in the graph
of \(d\). Since \(T\) is closed, \(T=d\in\mathscr{M}\).
This argument does not assume that the natural-domain product
\(TT\) has the same domain as \(T\).
\end{proof}

\begin{lemma}[Ring generation by bounded idempotents]
\label{lem:idempotent_generation}
If \(\mathscr{M}\cong\mathbb{M}_2(\mathscr{A})\) as a unital
algebra, then \(\mathscr{M}\) is generated as a ring by its
idempotents. In particular this holds for every von Neumann algebra
without finite type~I direct summands.
\end{lemma}
\begin{proof}
Use matrix units \(e_{ij}\), and write \(a e_{ij}\) for the
matrix having \(a\in\mathscr{A}\) in its \((i,j)\)-entry and
zero elsewhere. Every off-diagonal element is a difference of
idempotents, since
\[
 (e_{11}+a e_{12})^2=e_{11}+a e_{12},\qquad
 (e_{22}+a e_{21})^2=e_{22}+a e_{21}.
\]
Every diagonal corner is a product of off-diagonal elements:
\[
 a e_{11}=(a e_{12})e_{21},\qquad
 a e_{22}=(a e_{21})e_{12}.
\]
An arbitrary matrix is the sum of its four corners. Only ring
addition, subtraction, and multiplication have been used.

A von Neumann algebra without finite type~I direct summands has
two orthogonal equivalent projections whose sum is \(1\), and
hence a unital \(2\)-by-\(2\) matrix decomposition; see
\cite[Section~2, preceding Section~2.1]{Mori2020}.
\end{proof}

\subsection{Classification of all range-lattice isomorphisms}

\begin{theorem}[Bounded algebra maps and range-lattice isomorphisms]
\label{thm:range_map_classification}
Let \(\mathscr{M}\) and \(\mathscr{N}\) be von Neumann algebras
without finite type~I direct summands. There is a bijective
correspondence between real algebra isomorphisms
\(\rho:\mathscr{M}\to\mathscr{N}\) and lattice isomorphisms
\(F:\Aff(\mathscr{M})\to\Aff(\mathscr{N})\), given by
\begin{equation}\label{eq:bounded_ring_range_map}
 F(\ran a)=\ran\rho(a)\qquad(a\in\mathscr{M}).
\end{equation}
Here a real algebra isomorphism is a bijective, real-linear,
additive, multiplicative map; complex linearity and preservation
of the adjoint are not assumed.

Equivalently, every such \(F\) has the form
\begin{equation}\label{eq:bounded_jordan_range_map}
 F(\mathcal{V})=b\,J_s(\mathcal{V}),
\end{equation}
where \(b\in\mathscr{N}\) is positive and boundedly invertible,
\(J:\mathscr{M}\to\mathscr{N}\) is a normal complex-linear
Jordan \(*\)-isomorphism, and \(J_s\) is the canonical range map
from Proposition~\ref{prop:jordan}. Thus, for positive generators,
\[
 F(\ran a)=b\,\ran J(a)\qquad(a\in\mathscr{M}_+).
\]
The algebra map \(\rho\) in \eqref{eq:bounded_ring_range_map} is
unique. The correspondence respects composition.
\end{theorem}
\begin{proof}
Let \(F\) be a lattice isomorphism. By
Theorem~\ref{thm:complemented}, it restricts to a projection-lattice
isomorphism \(f:\mathscr{M}_{\mathrm{proj}}\to
\mathscr{N}_{\mathrm{proj}}\), characterized by
\[
 F(p\mathcal{H})=f(p)\mathcal{K}.
\]
Mori's coordinatization theorem \cite[Theorem~A]{Mori2020}
gives a unique ring isomorphism
\[
 \Psi:\mathcal{L}(\mathscr{M})\longrightarrow
        \mathcal{L}(\mathscr{N}),
 \qquad f(R(T))=R(\Psi(T))
       \quad(T\in\mathcal{L}(\mathscr{M})).
\]
Its hypothesis is satisfied because \(\mathscr{M}\) has neither
type~\(\mathrm{I}_1\) nor type~\(\mathrm{I}_2\) direct summands.

We claim that \(\Psi(\mathscr{M})=\mathscr{N}\).
Let \(e\in\mathscr{M}\) be an idempotent. The closed affiliated
subspaces \(\ran e=R(e)\mathcal{H}\) and
\(\ran(1-e)=R(1-e)\mathcal{H}\) are complements in the full
range lattice. Their images under \(F\) are therefore also
complements. They are precisely
\[
 R(\Psi(e))\mathcal{K},\qquad
 R(1-\Psi(e))\mathcal{K}.
\]
Lemma~\ref{lem:bounded_idempotent} implies
\(\Psi(e)\in\mathscr{N}\). Since
Lemma~\ref{lem:idempotent_generation} generates every bounded
element using finitely many bounded idempotents and ring
operations, \(\Psi(\mathscr{M})\subseteq\mathscr{N}\).
The same argument for \(F^{-1}\) and \(\Psi^{-1}\) gives
the reverse inclusion. Consequently
\(\rho=\Psi|_{\mathscr{M}}\) is a ring isomorphism onto
\(\mathscr{N}\). Since \(\mathscr{M}\) has no finite-dimensional
ideal, \cite[Lemma~2.1(2)]{Mori2020} makes \(\rho\) real-linear.

Conversely, any real algebra isomorphism
\(\rho:\mathscr{M}\to\mathscr{N}\) gives an order isomorphism
of the range lattices. Indeed, Douglas factorization gives
\[
 \ran a\subseteq\ran c
 \quad\Longleftrightarrow\quad a=cd\text{ for some }d\in\mathscr{M}
 \quad\Longleftrightarrow\quad
 \rho(a)=\rho(c)d'\text{ for some }d'\in\mathscr{N},
\]
which is equivalent to
\(\ran\rho(a)\subseteq\ran\rho(c)\).
This proves well-definedness, preservation and reflection of
order, and, using surjectivity of \(\rho\), surjectivity of
the induced range map.
For the \(\rho\) obtained from \(F\), this induced map agrees
with \(F\) on every closed affiliated subspace, because
\(R(\rho(p))=f(p)\) for projections \(p\).
Theorem~\ref{thm:nordgren_generation} then proves
\eqref{eq:bounded_ring_range_map} for every range.

For uniqueness, suppose \(\rho_1\) and \(\rho_2\) induce the
same \(F\). For every bounded idempotent \(e\), the idempotents
\(\rho_1(e)\) and \(\rho_2(e)\) have the same range
\(F(\ran e)\) and the same kernel \(F(\ran(1-e))\).
A bounded idempotent is determined by this range--kernel pair,
so \(\rho_1(e)=\rho_2(e)\). Ring generation now gives
\(\rho_1=\rho_2\) on all of \(\mathscr{M}\).
Formula~\eqref{eq:bounded_ring_range_map} also proves compatibility
with composition.

Finally, \cite[Lemma~2.1(3)]{Mori2020} writes
\[
 \rho(a)=s\psi(a)s^{-1}\qquad(a\in\mathscr{M}),
\]
where \(s\in\mathscr{N}\) is boundedly invertible and
\(\psi:\mathscr{M}\to\mathscr{N}\) is a real
\(*\)-isomorphism. By Lemma~\ref{lem:realjordan}, there is a
normal complex-linear Jordan \(*\)-isomorphism \(J_0\) agreeing
with \(\psi\) on positive elements and projections.
Write \(s=bu\), where \(b=(ss^*)^{1/2}\) is positive and
boundedly invertible and \(u\in\mathscr{N}\) is unitary, and
put \(J=\operatorname{Ad}_u\circ J_0\). For \(a\geq0\),
\[
 \ran\rho(a)=s\,\ran\psi(a)
            =b\,\ran J(a),
\]
which gives \eqref{eq:bounded_jordan_range_map}.
Conversely, that formula defines a lattice isomorphism by
Proposition~\ref{prop:jordan} and the bounded invertibility of
\(b\).
\end{proof}

The proof uses Mori's projection-to-ring coordinatization and his
bounded-algebra isomorphism lemma, together with Nordgren's generation
theorem. It does not require a classification of ring isomorphisms
on all locally measurable operators in type~\(\mathrm{II}\).
In particular, the passage to bounded operators is forced by actual
complements in the full range lattice.

\subsection{Exactly which projection maps extend}

For projections \(p,q\in\mathscr{M}\), write
\[
 \mathsf{C}_{\mathscr{M}}(p,q)
 \quad\Longleftrightarrow\quad
 p\mathcal{H}\cap q\mathcal{H}=\{0\}
 \ \text{and}\ p\mathcal{H}+q\mathcal{H}=\mathcal{H}.
\]
This is precisely the complement relation between these two elements
of \(\Aff(\mathscr{M})\). It is stronger than complementation in
the projection lattice, whose join uses closed span.

\begin{theorem}[Extension criterion for a specified projection map]
\label{thm:projection_extension}
Let \(\mathscr{M},\mathscr{N}\) have no finite type~I direct
summands, and let
\(f:\mathscr{M}_{\mathrm{proj}}\to\mathscr{N}_{\mathrm{proj}}\)
be a lattice isomorphism. Let \(\Psi\) be its unique ring
extension to locally measurable operators from
\cite[Theorem~A]{Mori2020}. The following are equivalent:
\begin{enumerate}[label=(\roman*),leftmargin=*]
\item There is a lattice isomorphism
      \(F:\Aff(\mathscr{M})\to\Aff(\mathscr{N})\) with
      \(F(p\mathcal{H})=f(p)\mathcal{K}\) for every projection \(p\).
\item For all projections \(p,q\in\mathscr{M}\),
      \[
       \mathsf{C}_{\mathscr{M}}(p,q)
       \quad\Longleftrightarrow\quad
       \mathsf{C}_{\mathscr{N}}(f(p),f(q)).
      \]
\item \(\Psi(\mathscr{M})=\mathscr{N}\).
\item There are a positive boundedly invertible \(b\in\mathscr{N}\)
      and a normal Jordan \(*\)-isomorphism
      \(J:\mathscr{M}\to\mathscr{N}\) such that
      \[
       f(p)\mathcal{K}=b\,J(p)\mathcal{K}
       \qquad(p\in\mathscr{M}_{\mathrm{proj}}).
      \]
\end{enumerate}
When an extension exists, it is unique and is
\(F(\mathcal{V})=bJ_s(\mathcal{V})\).
\end{theorem}
\begin{proof}
Condition (i) preserves the meet, join, and bounds in the full
range lattice, so it implies (ii).
For (ii)\(\Rightarrow\)(iii), apply the same bounded-idempotent
argument used in Theorem~\ref{thm:range_map_classification}:
the range and kernel of a bounded idempotent give a pair satisfying
\(\mathsf{C}_{\mathscr{M}}\), and their images are the range
supports of \(\Psi(e)\) and \(1-\Psi(e)\).
Lemma~\ref{lem:bounded_idempotent} makes \(\Psi(e)\) bounded.
Lemma~\ref{lem:idempotent_generation}, and then the reverse
implication in (ii), give
\(\Psi(\mathscr{M})\subseteq\mathscr{N}\) and
\(\Psi^{-1}(\mathscr{N})\subseteq\mathscr{M}\), respectively.
Thus (iii) holds.

Under (iii), \(\Psi|_{\mathscr{M}}\) is a ring isomorphism between
the bounded operator algebras. The real-linearity, bounded similarity, and Jordan
conversion in the proof of
Theorem~\ref{thm:range_map_classification} give (iv).
Condition (iv) gives (i) by the canonical Jordan range map and
bounded similarity. Uniqueness follows from
Theorem~\ref{thm:nordgren_generation}.
\end{proof}

Thus preservation of actual complements among the closed affiliated
subspaces is both necessary and sufficient for extension under these
hypotheses. Equivalently, the extra range-lattice condition forces the
coordinatizing ring map to preserve the bounded operator algebras.

\subsection{A normalized form for finite factors}

For type \(\mathrm{II}_1\) factors, the similarity in
Theorem~\ref{thm:range_map_classification} has a unique positive
normalization. We write \(\tau_{\mathscr{N}}\) for the normalized
faithful normal trace of \(\mathscr{N}\).

\begin{corollary}\label{cor:ii1_normal_form}
Let \(\mathscr{M}\) and \(\mathscr{N}\) be type
\(\mathrm{II}_1\) factors. For every lattice isomorphism
\(F:\Aff(\mathscr{M})\to\Aff(\mathscr{N})\), there is a unique
pair \((b,J)\) such that \(b\in\mathscr{N}\) is positive and
invertible, \(\tau_{\mathscr{N}}(b^2)=1\), and
\(J:\mathscr{M}\to\mathscr{N}\) is a normal complex-linear
Jordan \(*\)-isomorphism satisfying
\begin{equation}\label{eq:ii1_normal_form}
 F(\ran a)=\ran\bigl(b\,J(aa^*)^{1/2}\bigr)
 \qquad(a\in\mathscr{M}).
\end{equation}
The map \(J\) is either a \(*\)-isomorphism or a
\(*\)-anti-isomorphism. Conversely, every such pair defines a
lattice isomorphism by \eqref{eq:ii1_normal_form}.
\end{corollary}
\begin{proof}
Theorem~\ref{thm:range_map_classification} first gives the formula
with a bounded invertible implementer \(s\). Write
\(s=b_0u\), where \(b_0=(ss^*)^{1/2}>0\) is invertible and
\(u\in\mathscr{N}\) is unitary. Replacing \(J\) by
\(a\mapsto uJ(a)u^*\) replaces \(s\) by \(b_0\) without
changing any range. Multiplying the implementer by the positive
scalar \(\tau_{\mathscr{N}}(b_0^2)^{-1/2}\) gives the required
normalization. Kadison's factor alternative
\cite[Corollary~11]{Kadison1951} gives the assertion about \(J\).
The converse is part of Theorem~\ref{thm:range_map_classification}.

For uniqueness, associate to a Jordan \(*\)-isomorphism \(J\)
the real \(*\)-isomorphism
\[
 \psi_J(a)=
 \begin{cases}
 J(a),&\text{if \(J\) is multiplicative},\\
 J(a^*),&\text{if \(J\) is antimultiplicative}.
 \end{cases}
\]
In either case \(\psi_J\) agrees with \(J\) on self-adjoint
elements. The bounded ring isomorphism associated with
\eqref{eq:ii1_normal_form} is
\(\rho(a)=b\psi_J(a)b^{-1}\): multiplication on the right by
\(b^{-1}\) does not change a range, and
\(\psi_J(aa^*)=J(aa^*)\).
Suppose \((c,K)\) is another normalized pair for the same \(F\).
The uniqueness of the associated ring isomorphism in
Theorem~\ref{thm:range_map_classification} gives
\[
 b\psi_J(a)b^{-1}=c\psi_K(a)c^{-1}
 \qquad(a\in\mathscr{M}).
\]
Put \(w=c^{-1}b\). Since conjugation by \(w\) is the real
\(*\)-isomorphism \(\psi_K\psi_J^{-1}\), adjoint preservation
implies \(w^*w\in Z(\mathscr{N})=\mathbb{C}1\).
Thus \(w^*w=\lambda^2 1\) for some \(\lambda>0\).
Positivity of \(b,c\) gives
\[
 b c^{-2} b=\lambda^2 1,
 \qquad c^{-2}=\lambda^2 b^{-2},
 \qquad b=\lambda c.
\]
The trace normalization forces \(\lambda=1\), so \(b=c\) and
\(\psi_J=\psi_K\). Hence \(J\) and \(K\) agree on the
self-adjoint part and, by complex linearity, on all of
\(\mathscr{M}\).
\end{proof}

\begin{corollary}\label{cor:ii1_orthogonality}
In the normalized form of Corollary~\ref{cor:ii1_normal_form},
the restriction of \(F\) to the closed affiliated subspaces
preserves orthogonality if and only if \(b=1\), equivalently
if and only if \(F=J_s\).
\end{corollary}
\begin{proof}
If orthogonality is preserved, the images of
\(p\mathcal{H}\) and \((1-p)\mathcal{H}\) are orthogonal
for every projection \(p\in\mathscr{M}\). Since \(J\) maps
the projections onto those of \(\mathscr{N}\), this says
\(q b^2(1-q)=0\) for every \(q\in\PP{\mathscr{N}}\).
Taking adjoints shows that \(b^2\) commutes with every projection,
so it is scalar. Positivity and \(\tau_{\mathscr{N}}(b^2)=1\)
give \(b=1\). Conversely, \(J\) preserves orthogonality of
projections, so \(b=1\) has the stated property.
\end{proof}

The graph construction used in Nordgren's generation theorem
\cite[Theorem~2.1]{Nordgren1983} has a particularly short form for
finite factors: only a single sum of two closed affiliated
subspaces is needed.

\begin{proposition}\label{prop:ii1_two_closed}
If \(\mathscr{M}\) is a type \(\mathrm{II}_1\) factor, then
every \(\mathcal{V}\in\Aff(\mathscr{M})\) can be written
\[
 \mathcal{V}=e\mathcal{H}+q\mathcal{H}
 \qquad(e,q\in\PP{\mathscr{M}},\ e\wedge q=0),
\]
an algebraic direct sum of two closed affiliated subspaces.
In particular, a lattice homomorphism from
\(\Aff(\mathscr{M})\) into any lattice is determined by its
values on the closed affiliated subspaces.
\end{proposition}
\begin{proof}
The zero subspace is immediate. Otherwise write
\(\mathcal{V}=\ran a\) with \(a\in\mathscr{M}_+\), and put
\(p=R(a)\). Normality of the trace allows us to choose
\(\varepsilon>0\) such that
\[
 e=1_{[\varepsilon,\infty)}(a),\qquad
 \tau_{\mathscr{M}}(e)\geq\tfrac12\tau_{\mathscr{M}}(p).
\]
Set \(f=p-e\). Then \(\tau_{\mathscr{M}}(f)\leq
\tau_{\mathscr{M}}(e)\), so there is a partial isometry
\(u\in\mathscr{M}\) with \(u^*u=f\) and \(uu^*\leq e\).
Define the bounded operator \(t=u+af\). The ranges of \(u\)
and \(af\) are orthogonal, and therefore
\[
 t^*t=f+fa^2f\geq f,\qquad t=tf.
\]
Thus \(t\) is bounded below on \(f\mathcal{H}\), so its range
is closed. Let \(q=R(t)\); then \(q\mathcal{H}=\ran t\).
Since \(a\) is invertible on \(e\mathcal{H}\) and vanishes on
\((1-p)\mathcal{H}\),
\[
 \ran a=e\mathcal{H}+\ran(af)
       =e\mathcal{H}+\ran(u+af)
       =e\mathcal{H}+q\mathcal{H}.
\]
The middle equality uses \(\ran u\subseteq e\mathcal{H}\).
If \((u+af)\xi\in e\mathcal{H}\) for \(\xi\in f\mathcal{H}\),
then \(af\xi=0\), and hence \(\xi=0\) because \(a\) is
injective on \(p\mathcal{H}\). Thus \(e\wedge q=0\).
Finally, a lattice homomorphism preserves this binary join,
which proves the determination assertion.
\end{proof}

\subsection{A projection-lattice automorphism that does not extend}

Even in a type \(\mathrm{II}_1\) factor, the projection lattice
has automorphisms that fail the extension criterion of
Theorem~\ref{thm:projection_extension}. The following example
exhibits the failure at an actual sum of two closed subspaces.

\begin{example}\label{ex:nonextendible}
Let \(\mathscr{P}\subseteq\mathscr{B}(\mathcal{K})\) be a type
\(\mathrm{II}_1\) factor. Choose nonzero mutually orthogonal
projections \(e_n\in\mathscr{P}\) with \(\sum_{n\geq1}e_n=1\),
and set
\[
 a=\sum_{n\geq1}2^{-n}e_n,\qquad S=a^\dagger.
\]
The series for \(a\) converges in norm. The operator \(a\) is
positive and injective, with dense nonclosed range. Its Kaufman
inverse \(S\) is a positive self-adjoint, densely defined,
unbounded MvN-affiliated operator, with
\(\dom S=\ran a\) and \(S\geq1\). Since \(\mathscr{P}\) is
finite, \(S\) belongs to its classical measurable-operator
algebra.

Put
\[
 \mathscr{M}=\mathbb{M}_2(\mathscr{P}),\qquad
 \mathcal{H}=\mathcal{K}\oplus\mathcal{K},\qquad
 T=\begin{pmatrix}S&0\\0&1\end{pmatrix}.
\]
Then \(T\) is invertible in \(\mathcal{L}(\mathscr{M})\), with
bounded inverse \(\operatorname{diag}(a,1)\). Products in
\(\mathcal{L}(\mathscr{M})\) below are the strong products of
the classical measurable-operator algebra. The ring
automorphism \(R\mapsto TRT^{-1}\) induces the projection-lattice
automorphism
\[
 \varphi_T(r)=R(Tr)\qquad(r\in\PP{\mathscr{M}})
\]
by \cite[Proposition~3.1]{Mori2020}. Here
\(R(TrT^{-1})=R(Tr)\): right multiplication by an invertible
element of \(\mathcal L(\mathscr M)\) does not change the
left support. Take
\[
 p=\begin{pmatrix}1&0\\0&0\end{pmatrix},\qquad
 q=\frac12\begin{pmatrix}1&-1\\-1&1\end{pmatrix}.
\]
These projections have ranges
\(p\mathcal{H}=\mathcal{K}\oplus\{0\}\) and
\(q\mathcal{H}=\{(-\xi,\xi):\xi\in\mathcal{K}\}\), so
\[
 p\mathcal{H}+q\mathcal{H}=\mathcal{H},
 \qquad p\mathcal{H}\cap q\mathcal{H}=\{0\}.
\]
On the other hand,
\[
 \varphi_T(p)\mathcal{H}=\mathcal{K}\oplus\{0\},\qquad
 \varphi_T(q)\mathcal{H}
   =\{(-S\xi,\xi):\xi\in\dom S\}.
\]
For the second equality, the ordinary product \(Tq\) is closed
and has precisely the displayed range, which is closed because
\(S\) is closed. Thus taking its range projection does not
enlarge that range. Consequently
\[
 \varphi_T(p)\mathcal{H}+\varphi_T(q)\mathcal{H}
   =\mathcal{K}\oplus\dom S
   \ne\mathcal{H}.
\]
The sum is dense and proper. Its closure is \(\mathcal{H}\),
as required for the projection-lattice join, but its actual
vector sum cannot be the image of \(p\mathcal{H}+q\mathcal{H}\)
under a lattice automorphism of \(\Aff(\mathscr{M})\).
Hence \(\varphi_T\) has no such extension.

Every type \(\mathrm{II}_1\) factor admits a decomposition
\(\mathscr{M}\cong\mathbb{M}_2(\mathscr{P})\) of this form.
Thus, for every type \(\mathrm{II}_1\) factor, the restriction map
\[
 \operatorname{Aut}\bigl(\Aff(\mathscr{M})\bigr)
 \longrightarrow
 \operatorname{Aut}\bigl(\PP{\mathscr{M}}\bigr)
\]
is injective and has proper image. Injectivity follows from
Proposition~\ref{prop:ii1_two_closed}, or directly from Nordgren's
generation theorem \cite[Corollary~3.3]{Nordgren1983}.
\end{example}

\begin{remark}
An unbounded implementer cannot in general act on the full range
lattice by intersecting with its domain. If \(a\) is positive,
injective, and has proper dense range, then \(T=a^\dagger\)
sends both \(\mathcal H\cap\dom T\) and
\(\ran a\cap\dom T\) onto \(\mathcal H\). Thus the rule
\(\mathcal V\mapsto T(\mathcal V\cap\dom T)\) is not injective.
The bounded implementer in Theorem~\ref{thm:range_map_classification}
acts on every range without a domain restriction.
\end{remark}

\subsection{Abelian power automorphisms}

\begin{proposition}\label{prop:powers}
If \(\mathscr{M}\) is abelian and \(t>0\), then
\[
 F_t(\ran a)=\ran a^t,\qquad a\in \mathscr{M}_+,
\]
is a lattice automorphism of \(\Aff(\mathscr{M})\).
It fixes every closed affiliated subspace and satisfies
\(F_t(\mathcal{V}^\perp)=F_t(\mathcal{V})^\perp\).
\end{proposition}
\begin{proof}
For commuting positive \(a,b\), Douglas gives
\[
 \ran a\subseteq\ran b
 \Longleftrightarrow a\leq \kappa b\text{ for some }\kappa>0
 \Longleftrightarrow a^t\leq \kappa' b^t
                         \text{ for some }\kappa'>0.
\]
Thus the map is well defined and an order isomorphism,
with inverse \(F_{1/t}\).
Projection generators are fixed, and \(a,a^t\) have the
same support. Orthogonal complements therefore are fixed.
\end{proof}

For \(\mathscr{M}=L^\infty(0,1)\) on \(L^2(0,1)\), take \(a(s)=s\).
The vector \(\xi\), defined by \(\xi(s)=s\), belongs to \(\ran a\), but not to
\(\ran a^2\), because \(1/s\notin L^2(0,1)\).
Hence \(F_2\) is nontrivial.
If it were induced by a Jordan \(*\)-automorphism, that
automorphism would fix every projection and hence every
element by spectral approximation. This is impossible.
Even adjoining the orthogonal-complement map on
all affiliated subspaces therefore does not force a given
lattice automorphism to equal a canonical Jordan-induced map.
Here ``orthogonal-complement map'' is intentional: on the full range
lattice, \(\mathcal{V}^{\perp\perp}=\overline{\mathcal{V}}\),
so this map is not an orthocomplementation in the general-lattice
sense when nonclosed ranges occur. It is an orthocomplementation
on the closed affiliated subspaces, using their closed-sum join.

There is a related obstruction to reconstructing individual
ranges from the projection subspaces they contain. For
\(a\in\mathscr{M}_+\) and \(p\in\mathscr{M}_{\mathrm{proj}}\)
in an abelian algebra,
\[
 p\mathcal{H}\subseteq\ran a
 \Longleftrightarrow a\text{ is bounded below on }p\mathcal{H}
 \Longleftrightarrow p\mathcal{H}\subseteq\ran a^2.
\]
Consequently \(\ran a\) and \(\ran a^2\) can contain
exactly the same closed affiliated subspaces while being
different elements of \(\Aff(\mathscr{M})\).
Spectral truncations converging to a support projection
must not be treated as an automatic supremum formula
in the full range lattice.

\begin{corollary}[When the closed ranges determine a map]
\label{cor:core_faithfulness}
For a von Neumann algebra \(\mathscr{M}\), the following are equivalent:
\begin{enumerate}[label=(\roman*),leftmargin=*]
\item Every automorphism of \(\Aff(\mathscr{M})\) that fixes
      every closed affiliated subspace is the identity.
\item \(\Aff(\mathscr{M})\) is generated as a lattice by
      its complemented elements.
\item The maximal abelian direct summand of \(\mathscr{M}\)
      is finite-dimensional.
\end{enumerate}
\end{corollary}
\begin{proof}
The equivalence of (ii) and (iii) is Nordgren's theorem, and
(ii) implies (i). To prove the remaining implication, suppose
that the maximal abelian summand \(\mathscr{A}=z\mathscr{M}\)
is infinite-dimensional. Choose nonzero mutually orthogonal
projections \(p_n\in\mathscr{A}\), put \(p=\bigvee_n p_n\),
and set
\[
 a=(z-p)+\sum_{n\geq1}2^{-n}p_n\in\mathscr{A}_+.
\]
The ranges of \(a\) and \(a^2\) are different. Indeed, if
\(\xi_n\in p_n\mathcal{H}\) are unit vectors, then
\(\eta=\sum_{n\geq1}2^{-2n}\xi_n\) belongs to \(\ran a\),
whereas \(a^2\xi=\eta\) would imply \(p_n\xi=\xi_n\)
for every \(n\), which is impossible. Thus the power
automorphism \(F_2\) of Proposition~\ref{prop:powers} is
nontrivial on \(\Aff(\mathscr{A})\), while fixing all its
closed elements. Extend it by the identity on the complementary
central summand, using the finite central-product decomposition
of the range lattice. This contradicts (i).
\end{proof}

\subsection{A complete map theorem for type I factors}

The following map theorem follows from the closed-subspace result of
Fillmore--Longstaff \cite[Theorem~1]{FL}. The operator-range
preserver problem, including lattice isomorphisms of operator ranges,
has also been studied by Ding--Ji--Shi \cite{DJS2026}.

\begin{theorem}\label{thm:spatial}
Let \(\mathcal{H},\mathcal{K}\) be infinite-dimensional complex Hilbert spaces.
Every lattice isomorphism
\[
 F:\Aff(\mathscr{B}(\mathcal{H}))\longrightarrow\Aff(\mathscr{B}(\mathcal{K}))
\]
has the form \(F(\mathcal{V})=s(\mathcal{V})\), where \(s:\mathcal{H}\to \mathcal{K}\) is a
bounded invertible linear or conjugate-linear map.
Conversely every such \(s\) induces a lattice isomorphism.
\end{theorem}
\begin{proof}
Restrict \(F\) to its intrinsically defined closed elements.
Theorem~1 of Fillmore--Longstaff \cite{FL} gives such an
\(s\) on all closed subspaces.
Every one-dimensional subspace is an atom in
\(\Aff(\mathscr{B}(\mathcal{H}))\). For every line \(\mathcal{U}\),
\[
 \mathcal{U}\subseteq \mathcal{V}
 \Longleftrightarrow F(\mathcal{U})\subseteq F(\mathcal{V}).
\]
The lines determine a vector subspace, so \(F(\mathcal{V})=s(\mathcal{V})\)
for every operator range \(\mathcal{V}\), including nonclosed ones.
Conversely,
\(s(\ran a)=\ran(sas^{-1})\), and
\(sas^{-1}\) is bounded and complex-linear even when
\(s\) is conjugate-linear.
\end{proof}

In finite dimension \(n\geq3\), the corresponding maps
are semilinear projectivities, and the field automorphism
of \(\C\) need not be continuous. In dimension two,
any permutation of the one-dimensional subspaces gives a
lattice automorphism after fixing \(0,\mathcal{H}\).
These are map-level exceptions, not exceptions to
Theorem~\ref{thm:rigidity}.

\section{Reconstruction up to Jordan isomorphism}\label{sec:rigidity}

\subsection{The external rigidity input}

Mori's 2020 projection-lattice theorem \cite{Mori2020} relates
projection-lattice maps to ring isomorphisms of locally
measurable operators. Ayupov--Kudaybergenov \cite{AK2021}
settled the type \(\mathrm{II}_1\) ring rigidity issue, and
Mori \cite{Mori2023} settled the type \(\mathrm{II}_\infty\)
issue. We use the following consequence, directly contained
in \cite[Theorem~1.4]{Mori2023}.

\begin{theorem}[External projection rigidity]\label{thm:external}
Suppose neither \(\mathscr{M}\) nor \(\mathscr{N}\) has a nonzero finite type I
direct summand. If \(\PP{\mathscr{M}}\cong\PP{\mathscr{N}}\) as lattices,
there exists a real \(*\)-isomorphism \(\mathscr{M}\to \mathscr{N}\).
\end{theorem}

The cited theorem describes the original projection map
more precisely by a similarity involving an invertible locally
measurable operator. Its notation \(\mathrm{LS}(\mathscr{N})\) corresponds
to the locally measurable class \(\mathcal{L}(\mathscr{N})\) in
\GN, Definition~5.10. These operators are densely defined
and closed MvN-affiliated operators, and are not the full
set \(\mathscr{N}_{\mathrm{aff}}\).
Only the existence assertion in
Theorem~\ref{thm:external} is needed for object reconstruction.

\subsection{Recognizing the finite type I pieces from order}

We give the reduction explicitly so that small type I
summands are not hidden in a hypothesis.
All joins in this subsection are projection-lattice joins.

The center of a projection lattice is recognizable as follows:
\(z\) is central exactly when it has a complement \(w\) and
\[
 x=(x\wedge z)\vee(x\wedge w)\qquad\text{for every }x.
\]
Indeed, for a central \(z\) take \(w=1-z\).
Conversely, applying the identity to \(x=1-z\) forces
\(1-z\leq w\). Thus \(w\) commutes with \(z\), and the complement
conditions give \(w=(1-z)+(w\wedge z)=1-z\).
Every projection splits across \(z\) and
\(1-z\), so it commutes with \(z\).

A projection \(p\) is abelian exactly when the interval
\([0,p]\) is distributive. Its central carrier
\(\mathfrak{c}(p)\) is the least central majorant.
Both notions are therefore determined by the lattice.
For the first assertion, distributivity gives
\(e=(e\wedge f)\vee(e\wedge(p-f))\) for projections
\(e,f\leq p\), so every pair of projections in
\(p\mathscr{M}p\) commutes; spectral approximation finishes
the converse.

\begin{lemma}\label{lem:finiteI}
For a central nonzero \(z\) and an integer \(n\geq1\),
the algebra \(z\mathscr{M}\) is homogeneous of type \(\mathrm{I}_n\)
if and only if there are abelian projections
\(p_1,\ldots,p_n\) such that
\[
 \mathfrak{c}(p_i)=z,\qquad
 s_i=\bigvee_{j\leq i}p_j,\qquad s_n=z,\qquad
 p_i\wedge s_{i-1}=0,
\]
where \(s_0=0\).
\end{lemma}
\begin{proof}
Diagonal matrix-unit projections prove necessity.
For sufficiency let \(r_i=s_i-s_{i-1}\).
Polar decomposition of \((z-s_{i-1})p_i\) gives
\[
 r_i\sim p_i-(p_i\wedge s_{i-1})=p_i.
\]
To see the range-support assertion here, the orthogonal
complement in \(s_i\mathcal{H}\) of
\(\overline{(z-s_{i-1})p_i\mathcal{H}}\) is \(s_{i-1}\mathcal{H}\).
The initial support assertion follows from
\(\nul((z-s_{i-1})p_i)\cap p_i\mathcal{H}
  =(p_i\wedge s_{i-1})\mathcal{H}\).
Thus the \(r_i\) are orthogonal abelian projections of full
central carrier \(z\), with sum \(z\).

Any two abelian projections with the same central carrier
are equivalent \cite[III.1.3.10]{Blackadar}. For detail, the
comparison theorem \cite[III.1.1.10]{Blackadar} permits
a central splitting on which one is subequivalent to the
other. On a part where \(p\precsim q\), choose
\(e\leq q\) equivalent to \(p\).
As \(q\mathscr{M}q\) is abelian, \(e\mathscr{M}(q-e)=0\).
The central-support criterion \cite[III.1.1.7]{Blackadar} for this equality and
\(\mathfrak{c}(e)=\mathfrak{c}(q)\) force \(q-e=0\).
The other comparison part is identical.
Hence the \(r_i\) are mutually equivalent. Choose partial isometries
\(v_i\) with \(v_i^*v_i=r_1\), \(v_iv_i^*=r_i\), and \(v_1=r_1\).
Then
\[
 z\mathscr{M}\longrightarrow\mathbb{M}_n(r_1\mathscr{M}r_1),
 \qquad a\longmapsto[v_i^*av_j]_{i,j=1}^n,
\]
is a \(*\)-isomorphism with inverse
\([a_{ij}]\mapsto\sum_{i,j}v_i a_{ij}v_j^*\).
The corner is abelian, so \(z\mathscr{M}\) is homogeneous of type
\(\mathrm{I}_n\).
\end{proof}

By the homogeneous type~I decomposition
\cite[III.1.5.12--III.1.5.15]{Blackadar}, there is a largest central
projection \(z_n\) for the property in Lemma~\ref{lem:finiteI};
we set \(z_n=0\) when that summand is absent. The lemma shows that an order
isomorphism of projection lattices identifies each \(z_n\),
including \(n=1,2\). It also identifies their supremum
\(z_{\mathrm{fin}}=\bigvee_{n\geq1}z_n\) in the complete
projection lattice.

\begin{proposition}[Projection order determines the Jordan algebra]
\label{prop:projectionrigidity}
For arbitrary complex von Neumann algebras,
\[
 \PP{\mathscr{M}}\cong\PP{\mathscr{N}}
 \quad\Longleftrightarrow\quad \mathscr{M}\jiso \mathscr{N}.
\]
\end{proposition}

\begin{proof}
The reverse implication follows immediately from the fact that a
Jordan \(*\)-isomorphism preserves projections and their order.

For the forward implication, suppose that
\[
F:\PP{\mathscr{M}}\longrightarrow\PP{\mathscr{N}}
\]
is a lattice isomorphism. For each \(n\geq1\), let \(z_n\)
(resp., \(w_n\)) denote the largest central projection of
\(\mathscr{M}\) (resp., \(\mathscr{N}\)) corresponding to a
homogeneous type~\(\mathrm{I}_n\) direct summand, taking this
projection to be zero if no such summand exists.
By Lemma~\ref{lem:finiteI}, these projections are characterized
entirely in terms of the order structure of the projection
lattice. Consequently,
\[
F(z_n)=w_n,\qquad n\geq1.
\]
Set
\[
z_{\mathrm{fin}}=\bigvee_{n\geq1}z_n,\qquad
w_{\mathrm{fin}}=\bigvee_{n\geq1}w_n,
\]
and let \(z_\infty=1-z_{\mathrm{fin}}\) and
\(w_\infty=1-w_{\mathrm{fin}}\). Since \(F\) preserves arbitrary
suprema and central complements, we have
\[
F(z_{\mathrm{fin}})=w_{\mathrm{fin}},
\qquad F(z_\infty)=w_\infty.
\]

We first consider the homogeneous finite type~I summands.
For every \(n\) with \(z_n\neq0\), there exist abelian von
Neumann algebras \(\mathscr{A}_n\) and \(\mathscr{B}_n\) such that
\[
z_n\mathscr{M}\cong\mathbb{M}_n(\mathscr{A}_n),
\qquad
w_n\mathscr{N}\cong\mathbb{M}_n(\mathscr{B}_n).
\]

The restriction of \(F\) gives a lattice isomorphism
\[
F_n:(z_n\mathscr{M})_{\mathrm{proj}}
\longrightarrow
(w_n\mathscr{N})_{\mathrm{proj}}.
\]
Since central projections are characterized intrinsically
by the lattice structure, as observed above,
\(F_n\) maps the central projections of
\(z_n\mathscr{M}\) bijectively onto those of
\(w_n\mathscr{N}\). Now
\[
Z(\mathbb{M}_n(\mathscr{A}_n))
=\mathscr{A}_n I_n,
\qquad
Z(\mathbb{M}_n(\mathscr{B}_n))
=\mathscr{B}_n I_n.
\]
Consequently, \(F_n\) induces an isomorphism
\[
(\mathscr{A}_n)_{\mathrm{proj}}
\cong
(\mathscr{B}_n)_{\mathrm{proj}}
\]
of complete Boolean algebras.
 This Boolean
isomorphism extends to a normal \(*\)-isomorphism
\[
\theta_n:\mathscr{A}_n\longrightarrow\mathscr{B}_n.
\]
Indeed, one first defines \(\theta_n\) on finite spectral
sums by transporting their spectral projections, and then
extends it to the whole algebra by uniform approximation.
Preservation of arbitrary suprema of projections ensures
normality. Applying \(\theta_n\) entrywise to matrices
therefore yields a normal \(*\)-isomorphism
\[
J_n:z_n\mathscr{M}\longrightarrow w_n\mathscr{N}.
\]

Next, by the maximality of the projections \(z_n\) and
\(w_n\), neither \(z_\infty\mathscr{M}\) nor
\(w_\infty\mathscr{N}\) has a nonzero finite type~I direct
summand. Moreover, \(F\) restricts to a lattice isomorphism
between their projection lattices. Thus, whenever these
summands are nonzero, Theorem~\ref{thm:external} gives a
real \(*\)-isomorphism between them, which, by
Lemma~\ref{lem:realjordan}, yields a normal Jordan
\(*\)-isomorphism
\[
J_\infty:z_\infty\mathscr{M}
\longrightarrow w_\infty\mathscr{N}.
\]
If the complementary summands vanish, this step is omitted.

Finally, using the central decompositions
\[
\mathscr{M}\cong
\left(\prod_{n\geq1}^{\ell^\infty}z_n\mathscr{M}\right)
\oplus z_\infty\mathscr{M},
\qquad
\mathscr{N}\cong
\left(\prod_{n\geq1}^{\ell^\infty}w_n\mathscr{N}\right)
\oplus w_\infty\mathscr{N},
\]
we assemble the maps \(J_n\) and \(J_\infty\)
componentwise. Since each component map is isometric,
the resulting map is well-defined on the bounded direct
products. It is a bijective Jordan \(*\)-homomorphism,
and its normality follows from the normality of the
component maps. Hence
\[
\mathscr{M}\jiso\mathscr{N},
\]
as desired.
\end{proof}

\Needspace{11\baselineskip}
\begin{theorem}[Object reconstruction]\label{thm:rigidity}
For arbitrary complex von Neumann algebras \(\mathscr{M},\mathscr{N}\),
the following are equivalent:
\begin{enumerate}[label=(\roman*),leftmargin=*]
\item \(\Aff(\mathscr{M})\cong\Aff(\mathscr{N})\) as abstract lattices;
\item \(\PP{\mathscr{M}}\cong\PP{\mathscr{N}}\) as ordered projection lattices;
\item \(\mathscr{M}\jiso \mathscr{N}\).
\end{enumerate}
There is no separability or \(\sigma\)-finiteness hypothesis.
\end{theorem}
\begin{proof}
Theorem~\ref{thm:complemented} gives (i)\(\Rightarrow\)(ii).
Proposition~\ref{prop:projectionrigidity} gives
(ii)\(\Rightarrow\)(iii).
Proposition~\ref{prop:jordan} gives
(iii)\(\Rightarrow\)(i).
\end{proof}

\subsection{Consequences for associative reconstruction}

Kadison's decomposition theorem \cite[Theorem~10]{Kadison1951}
splits a Jordan \(*\)-isomorphism of von Neumann algebras,
over central summands, into a \(*\)-isomorphism and a
\(*\)-anti-isomorphism. Here Kadison's historical term
``\(C^*\)-isomorphism'' denotes the Jordan notion used in this paper.
Hence, for factors \cite[Corollary~11]{Kadison1951},
\begin{equation}\label{eq:factor}
 \Aff(\mathscr{M})\cong\Aff(\mathscr{N})
 \quad\Longleftrightarrow\quad
 \mathscr{M}\cong \mathscr{N}\ \text{or}\ \mathscr{M}\cong \mathscr{N}^{\op}.
\end{equation}
For general algebras, different central summands may have
different orientations.

\begin{example}[Failure of associative rigidity]\label{ex:connes}
For every \(0<\lambda<1\), Connes \cite{Connes1975} constructed
a type \(\mathrm{III}_\lambda\) factor \(\mathscr{P}_\lambda\),
acting on a separable Hilbert space, that is not anti-isomorphic
to itself. For any such factor \(\mathscr{P}=\mathscr{P}_\lambda\),
\[
 \mathscr{P}\not\cong \mathscr{P}^{\op},
 \qquad
 \Aff(\mathscr{P})\cong\Aff(\mathscr{P}^{\op}).
\]
Thus associative \(*\)-rigidity fails even for factors
acting on separable Hilbert spaces.

The lattice isomorphism can be made concrete. If
\(\mathscr{P}\subseteq\mathscr{B}(\mathcal{H})\), let
\(c:\mathcal{H}\to\overline{\mathcal{H}}\) be the canonical
conjugate-linear isometry onto the conjugate Hilbert space, and
represent \(a^{\mathrm{op}}\) by \(ca^*c^{-1}\).
This is a faithful normal \(*\)-representation of
\(\mathscr{P}^{\mathrm{op}}\). For a positive generator \(a\),
\(\ran(cac^{-1})=c(\ran a)\); thus
\(\mathcal{V}\mapsto c(\mathcal{V})\) implements the displayed
lattice isomorphism.
\end{example}

\begin{example}[A global anti-isomorphism is also insufficient]
Let \(\mathscr{P}\not\cong \mathscr{P}^{\op}\) as above, and put
\[
 \mathscr{M}=\mathscr{P}\oplus \mathscr{P}^{\op},\qquad \mathscr{N}=\mathscr{P}\oplus \mathscr{P}.
\]
These algebras are Jordan \(*\)-isomorphic, so their
affiliated-subspace lattices are isomorphic.
Their minimal central summands show that they are not
\(*\)-isomorphic. Since \(\mathscr{M}^{\op}\cong \mathscr{M}\), they are
not \(*\)-anti-isomorphic either.
\end{example}

Associative reconstruction does hold within classes in
which the central orientation choices do not change the
algebra isomorphism type, for example type I algebras.
For factors, self-oppositeness of one of the algebras
eliminates the ambiguity in \eqref{eq:factor}.
Self-oppositeness of an entire nonfactor algebra alone
does not eliminate independent central orientation
choices, as the preceding example shows.

\section{An explicit realization criterion in the abelian case}
\label{sec:abelian_recognition}

The abelian situation permits a construction from Boolean
data that includes the nonclosed ranges.
Let \(\N_0=\{0,1,2,\ldots\}\).

\begin{definition}[The Boolean sequence construction]
For a Boolean algebra \(B\), let
\[
 \Inc(B)=\{b=(b_n)_{n\in\N_0}:b_n\leq b_{n+1}\}.
\]
Define
\[
 b\preccurlyeq_{\mathrm{sh}}c
 \quad\Longleftrightarrow\quad
 \exists k\in\N_0\ \forall n\in\N_0,\quad b_n\leq c_{n+k}.
\]
Let \(b\sim_{\mathrm{sh}}c\) mean mutual comparison, and put
\[
 \mathfrak{S}(B)=\Inc(B)/{\sim_{\mathrm{sh}}}.
\]
Constant sequences define an embedding
\(\iota_B:B\to\mathfrak{S}(B)\).
\end{definition}

\begin{lemma}\label{lem:sequence_lattice}
\(\mathfrak{S}(B)\) is a bounded distributive lattice with
\[
 [b]\vee[c]=[(b_n\vee c_n)_n],\qquad
 [b]\wedge[c]=[(b_n\wedge c_n)_n].
\]
\end{lemma}
\begin{proof}
The relation is a preorder: transitivity adds the
two witnessing shifts.
If two comparisons have shifts \(k,l\), increasingness
allows the common shift \(\max(k,l)\). This proves that
the componentwise operations respect equivalence and
have the required upper- and lower-bound properties.
Distributivity follows componentwise from \(B\).
The constant zero and one sequences are the bounds.
\end{proof}

\begin{lemma}[The complemented elements of the sequence lattice]
\label{lem:sequence_complements}
For every Boolean algebra \(B\),
\[
 \Comp(\mathfrak{S}(B))=\iota_B(B).
\]
A sequence represents a complemented element exactly when it is
eventually constant. No completeness assumption on \(B\) is needed.
\end{lemma}
\begin{proof}
Suppose \([b]\) and \([c]\) are complements. The equation
\([b]\wedge[c]=0\) implies \(b_n\wedge c_n=0\) for every \(n\).
The equation \([b]\vee[c]=1\) implies
\(b_k\vee c_k=1\) for some \(k\). If \(n\geq k\), then
\(b_n\geq b_k\), \(c_n\geq c_k\), and disjointness gives
\[
 b_n\leq c_n^{\complement}\leq c_k^{\complement}=b_k.
\]
Thus \(b_n=b_k\), and similarly \(c_n=c_k\).
Conversely, an increasing sequence eventually equal to \(b\)
is shift-equivalent to the constant sequence \(b\), which has
the constant Boolean complement. Here
\(c^{\complement}\) denotes the unique Boolean complement of \(c\).
\end{proof}

\begin{theorem}[Abelian sequence representation]\label{thm:sequences}
For an abelian von Neumann algebra \(\mathscr{M}\), with
\(B=\PP{\mathscr{M}}\), the rule
\begin{equation}\label{eq:sequence_map}
 [b]\longmapsto\ran a_b,\qquad
 a_b=\sum_{n=0}^{\infty}2^{-n-1}b_n,
\end{equation}
is a lattice isomorphism
\(\mathfrak{S}(B)\cong\Aff(\mathscr{M})\).
It sends \(\iota_B(p)\) to \(p\mathcal{H}\).
\end{theorem}
\begin{proof}
The series converges in norm.
Set \(d_0=b_0\) and \(d_n=b_n-b_{n-1}\) for \(n\geq1\).
The \(d_n\) are orthogonal projections, and summing the
geometric tails gives
\[
 a_b=\sum_{n\geq0}2^{-n}d_n,\qquad
 1_{[2^{-n},\infty)}(a_b)=b_n.
\]
The second identity is exact: the possible nonzero spectral
values are the dyadic numbers \(2^{-m}\).

If \(b_n\leq c_{n+k}\) for all \(n\), then
\[
 a_b\leq\sum_{n\geq0}2^{-n-1}c_{n+k}
       \leq2^k a_c.
\]
Conversely, if \(a_b\leq \kappa a_c\), choose \(k\geq0\)
with \(2^k\geq \kappa\). Pointwise on the spectral projection
\(b_n\), we have \(a_b\geq2^{-n}\), and hence
\(a_c\geq2^{-n-k}\) there;
the spectral-cut identity gives \(b_n\leq c_{n+k}\).
Thus
\[
 b\preccurlyeq_{\mathrm{sh}}c
 \Longleftrightarrow a_b\leq \kappa a_c\text{ for some }\kappa>0
 \Longleftrightarrow\ran a_b\subseteq\ran a_c.
\]
The last step uses commutativity and Douglas.
This proves that \eqref{eq:sequence_map} is a well-defined
order embedding.

For surjectivity, take a positive generator \(0\leq f\leq 1\)
and put \(b_n=1_{[2^{-n},\infty)}(f)\).
Scalar functional calculus shows
\[
 \tfrac12 f\leq a_b\leq f.
\]
Hence \(\ran a_b=\ran f\). Finally a constant sequence
with value \(p\) gives \(a_b=p\).
\end{proof}

In this model closure is particularly transparent:
\begin{equation}\label{eq:sequence_closure}
 c([b])=\iota_B\left(\bigvee_{n\geq0}b_n\right).
\end{equation}
The join on the right belongs to the Boolean core.
The class \([b]\) is complemented exactly when
\(b_k=\bigvee_n b_n\) for some finite \(k\).
Indeed, comparison of the constant supremum sequence
with \(b\) is precisely this eventual attainment condition.

We next characterize the Boolean algebras that occur in the construction.
For a Boolean algebra \(B\), a \emph{proper filter} is a nonempty
upward-closed subset, closed under binary meets and not containing \(0\).
An \emph{ultrafilter} is a maximal proper filter.
The \emph{Stone space} \(\Stone(B)\) consists of these ultrafilters,
with the topology having the clopen sets
\(\widehat b=\{\mathfrak{f}:b\in\mathfrak{f}\}\), \(b\in B\),
as a base. It is compact and Hausdorff; see
\cite[Ch.~11]{DaveyPriestley} and \cite[Theorems~7.13--7.14]{BGL}.

\begin{definition}[Admissible Boolean algebras]\label{def:admissible}
Let \(B\) be a nontrivial complete Boolean algebra. A \emph{finite normal
positive measure} on \(B\) is a map \(\mu:B\to[0,\infty)\) such that
\(\mu(0)=0\), \(\mu(b\vee c)=\mu(b)+\mu(c)\) whenever \(b\wedge c=0\),
and
\[
 \mu\!\left(\bigvee_\alpha b_\alpha\right)
   =\sup_\alpha\mu(b_\alpha)
\]
for every increasing net \((b_\alpha)\) in \(B\).
A family \(\mathcal{F}\) of such measures is \emph{separating} if, for
every \(0\ne b\in B\), some \(\mu\in\mathcal{F}\) satisfies \(\mu(b)>0\).
A nontrivial Boolean algebra is \emph{von Neumann admissible} if it is complete and admits such a family.
\end{definition}

Here normality concerns arbitrary increasing nets. Equivalently, it is
complete additivity on arbitrary pairwise disjoint families:
\[
 \mu\!\left(\bigvee_{i\in I}b_i\right)
   =\sum_{i\in I}\mu(b_i),
 \qquad b_i\wedge b_j=0\quad(i\ne j),
\]
where the sum is the supremum of its finite partial sums. One implication
uses the net of finite joins. For the converse, well-order the elements of
an increasing directed family and replace each element by its difference
from the join of its predecessors. The resulting disjoint family has the
same supremum; every finite join of its elements lies below an element of
the original directed family.

\begin{proposition}[Boolean measure admissibility]\label{prop:boolean_admissibility}
Let \(B\) be a nontrivial complete Boolean algebra, put
\(K=\operatorname{Stone}(B)\), and let \(\mathscr{A}_B=C(K)\).
Then \(B\) is von Neumann admissible if and only if
\(\mathscr{A}_B\) is a \(W^*\)-algebra.
\end{proposition}

\begin{proof}
Write \(\widehat b\) for the clopen subset of \(K\) corresponding to
\(b\in B\), and identify \(b\) with the projection
\(p_b=\mathbf{1}_{\widehat b}\) in \(\mathscr{A}_B\).
Completeness of \(B\) makes \(K\) Stonean: the closure of a union of
clopen sets \(\widehat b_i\) is the clopen set
\(\widehat{\bigvee_i b_i}\). Consequently \(C(K)\) is monotone complete:
every bounded increasing net in \(C(K)_+\) has a supremum in \(C(K)_+\).
See the discussion following \cite[Theorem~8.1]{BGL}.

Let \(\mu\) be a finite normal positive measure on \(B\). Finite
additivity defines a positive linear functional on the clopen step
functions by
\[
 \varphi_\mu\!\left(\sum_{j=1}^{m}\lambda_j p_{b_j}\right)
   =\sum_{j=1}^{m}\lambda_j\mu(b_j),
\]
using a finite disjoint clopen partition. Refining partitions proves that
this definition is independent of the chosen expression. The estimate
\(\lvert\varphi_\mu(f)\rvert\leq\mu(1)\lVert f\rVert\) and the uniform
density of the clopen step functions give a unique bounded positive
extension \(\varphi_\mu\) to \(C(K)\).

We verify its normality before using any von Neumann algebra structure.
Let \((f_\alpha)\) be an arbitrary increasing net with
\(0\leq f_\alpha\uparrow f\) in the order of \(C(K)\), put
\(h_\alpha=f-f_\alpha\), and fix \(\varepsilon>0\). The sets
\[
 U_\alpha=
 \overline{\{t\in K:h_\alpha(t)>\varepsilon\}}
\]
are clopen, and their projections \(q_\alpha=\mathbf{1}_{U_\alpha}\)
decrease. Their infimum is zero: a nonzero projection \(q\) below every
\(q_\alpha\) would satisfy
\(\varepsilon q\leq h_\alpha\) for every \(\alpha\), contradicting
\(\inf_\alpha h_\alpha=0\). Finiteness and normality of \(\mu\), applied
to the Boolean complements of the \(q_\alpha\), therefore give
\(\mu(q_\alpha)\downarrow0\). Pointwise on \(K\),
\[
 0\leq h_\alpha
   \leq\varepsilon 1+\lVert f\rVert q_\alpha.
\]
It follows that
\[
 0\leq\varphi_\mu(f)-\varphi_\mu(f_\alpha)
   \leq\varepsilon\mu(1)+\lVert f\rVert\mu(q_\alpha).
\]
First let \(\alpha\) increase, and then let \(\varepsilon\downarrow0\).
Thus \(\varphi_\mu\) is normal.

Suppose now that the measures separate \(B\). Enlarge the family by all
restrictions \(\mu_b(c)=\mu(b\wedge c)\), where \(b\in B\). These
measures remain finite and normal, since meeting with a fixed Boolean
element preserves arbitrary joins. Their extensions satisfy
\(\varphi_{\mu_b}(f)=\varphi_\mu(p_bf)\), first on clopen step functions
and then by norm continuity on \(C(K)\).
Every nonzero self-adjoint \(f\in C(K)\) has a nonempty clopen region
\(\widehat b\) on which either \(f\geq\delta\) or \(f\leq-\delta\),
for some \(\delta>0\). Choosing \(\mu\) with \(\mu(b)>0\) therefore
gives \(\lvert\varphi_{\mu_b}(f)\rvert\geq\delta\mu(b)>0\).
Thus the nonzero extended functionals, after normalization, are normal
states separating all self-adjoint elements. Dixmier's characterization, in the form
\cite[Theorem~7.19]{BGL}, now implies that \(C(K)\) is a \(W^*\)-algebra.

Conversely, if \(C(K)\) is a \(W^*\)-algebra, its normal positive
functionals separate its positive cone. Restricting them to the
projections gives finite positive measures on \(B\). These measures
preserve suprema of increasing nets of projections, and hence are normal
and separate \(B\). The equivalence of normality and weak* continuity
used here is \cite[Theorem~7.22(ii)]{BGL}.
\end{proof}

\begin{theorem}[Distributive recognition]\label{thm:abelian_recognition}
Let \(L\) be a nontrivial bounded distributive lattice and
let \(B=\Comp(L)\), with its Boolean algebra structure.
The following are equivalent:
\begin{enumerate}[label=(\roman*),leftmargin=*]
\item \(L\cong\Aff(\mathscr{M})\) for a von Neumann algebra \(\mathscr{M}\);
\item \(B\) is von Neumann admissible and
      \(L\cong\mathfrak{S}(B)\).
\end{enumerate}
The isomorphism in \textnormal{(ii)} can be chosen to send each
\(b\in B\) to its constant-sequence class \(\iota_B(b)\).
When these conditions hold, a realization is \(\mathscr{A}_B\), and
it is unique up to normal \(*\)-isomorphism.
\end{theorem}
\begin{proof}
If \(L\) is realized, Proposition~\ref{prop:abelian}
forces \(\mathscr{M}\) to be abelian.
Theorem~\ref{thm:complemented} identifies \(B\) with
\(\PP{\mathscr{M}}\). Finite linear combinations of projections are
norm dense in an abelian von Neumann algebra, so the
Stone/Gelfand construction identifies \(\mathscr{M}\) with
\(C(\Stone(B))\). Its Banach predual makes \(B\)
admissible. Theorem~\ref{thm:sequences} gives the required
map fixing the Boolean core.

Conversely, admissibility and Sakai provide a faithful
normal representation of \(\mathscr{A}_B\) as an abelian von
Neumann algebra, with projection algebra \(B\).
Compose an isomorphism \(F:L\to\mathfrak{S}(B)\) with
\eqref{eq:sequence_map}. By Lemma~\ref{lem:sequence_complements},
the restriction of \(F\) to \(B\), followed by \(\iota_B^{-1}\),
is a Boolean automorphism \(\alpha\) of \(B\).
Applying \(\alpha^{-1}\) componentwise to the target sequences
normalizes \(F\) on \(B\).
Uniqueness follows either from the Stone construction
or from reconstruction of the abelian algebra from its
Boolean projection algebra.
\end{proof}

The criterion uses the Boolean algebra intrinsically recovered
from \(L\), its increasing sequences, and normal measures on that
Boolean algebra. It does not require an unspecified coefficient
von Neumann algebra. In particular,
Lemma~\ref{lem:sequence_complements} gives the following exact
criterion for the sequence construction itself.

\begin{corollary}\label{cor:boolean_sequence_recognition}
For a nontrivial Boolean algebra \(B\),
\(\mathfrak{S}(B)\) is realizable if and only if \(B\) is
von Neumann admissible.
\end{corollary}
\begin{proof}
Admissibility gives a realization by Theorem~\ref{thm:sequences}.
Conversely, any realization is abelian, and its projection algebra
is order-isomorphic to
\(\Comp(\mathfrak{S}(B))=\iota_B(B)\). Restrictions of normal
positive functionals therefore make \(B\) admissible.
\end{proof}

\begin{example}[An infinite atomic commutative realization]
\label{ex:ellinfty_sequences}
Let \(B=\mathcal{P}(\mathbb{N})\). Point evaluations at the integers
form a separating family of finite normal measures, so
\[
 \mathfrak{S}(\mathcal{P}(\mathbb{N}))
 \cong\Aff(\ell^\infty(\mathbb{N})).
\]
In the diagonal representation on \(\ell^2(\mathbb{N})\), the
sequence \(b_0=\varnothing\), \(b_n=\{1,\ldots,n\}\) gives
\[
 a_b=\operatorname{diag}(2^{-j})_{j\geq1},\qquad
 \ran a_b=
 \left\{\xi\in\ell^2(\mathbb{N}):
          \sum_{j\geq1}4^j|\xi_j|^2<\infty\right\}.
\]
This range is dense and proper, and it contains every coordinate
line. The lattice is atomic but not atomistic; it is also neither
complemented nor complete. Its complemented elements form
\(\mathcal{P}(\mathbb{N})\), which itself is nonrealizable as a
full range lattice. Thus passing from the Boolean algebra to
\(\mathfrak{S}(B)\) changes the realization question substantially.
\end{example}

\begin{example}[A diffuse commutative realization]
\label{ex:diffuse_sequences}
Let \(B\) be the Boolean algebra of Lebesgue measurable subsets
of \((0,1)\), modulo null sets. It is complete, and Lebesgue
measure is a faithful finite normal measure. Hence
\[
 \mathfrak{S}(B)\cong\Aff(L^\infty(0,1)).
\]
This is an atomless distributive realization. For \(\alpha>0\),
multiplication by \(s^\alpha\) on \(L^2(0,1)\) has range
\[
 \mathcal{V}_\alpha=
 \left\{\xi\in L^2(0,1):
     \int_0^1 |\xi(s)|^2s^{-2\alpha}\,\mathrm{d}s<\infty\right\}.
\]
These are also the domains of the self-adjoint multiplication
operators \(T_\alpha\xi(s)=s^{-\alpha}\xi(s)\).
Each range is dense and proper. If \(\alpha>\beta>0\), then
\(\mathcal{V}_\alpha\subsetneq\mathcal{V}_\beta\): the function
\(\xi(s)=s^{\alpha-1/2}\) belongs to
\(\mathcal{V}_\beta\) but not to \(\mathcal{V}_\alpha\).
All these different lattice elements have the same intrinsic closure.
\end{example}

\begin{example}[A nonrealizable distributive sequence lattice]
\label{ex:finite_cofinite}
Let \(B_{\mathrm{fc}}\) be the Boolean algebra of finite and
cofinite subsets of \(\mathbb{N}\). It is not complete: the
family of singleton sets consisting of even integers has no
least upper bound in \(B_{\mathrm{fc}}\). An upper bound must
be cofinite, and another odd integer can always be removed
to produce a smaller upper bound.
The lattice \(\mathfrak{S}(B_{\mathrm{fc}})\) is bounded and
distributive, but its complemented elements form precisely
\(B_{\mathrm{fc}}\), by Lemma~\ref{lem:sequence_complements}.
It therefore cannot be an affiliated-subspace lattice, whose
complemented elements always form a complete lattice.
\end{example}

\begin{example}[Why uniform shifts require commutativity]
In \(\mathscr{B}(\mathcal{H})\), where \(\mathcal{H}=\ell^2(\N)\)
has standard orthonormal basis \((\xi_j)_{j\geq1}\), let
\(b\xi_j=2^{-j}\xi_j\) and
\(\eta=\sum_{j\geq1}4^{-j}\xi_j\).
Then \(\eta=b(\sum_j2^{-j}\xi_j)\), so the rank-one projection
\(p\) onto \(\C \eta\) satisfies \(\ran p\subseteq\ran b\).
However, \(p\) lies below none of
\(q_n=1_{[2^{-n},\infty)}(b)\), since \(q_n\mathcal{H}\) is a
finite-coordinate subspace and \(\eta\) has every coordinate
nonzero. The constant sequence \(p\) is not dominated by
\((q_n)\) after any uniform shift.
Thus the order in Theorem~\ref{thm:sequences} cannot be
used unchanged in the nonabelian setting.
\end{example}

\section{General realizability and analytic coordinatization}
\label{sec:recognition}

\subsection{Order-theoretic restrictions}

The preceding results give several necessary conditions on a nontrivial
realizable lattice \(L\):
\begin{enumerate}[label=(\roman*),leftmargin=*]
\item \(L\) is bounded and modular
      (Corollary~\ref{cor:modular}).
\item The ordered set \(C=\Comp(L)\) is a complete projection
      lattice, and every \(x\in L\) has a least majorant
      \(c_L(x)\) in \(C\)
      (Theorem~\ref{thm:complemented} and Corollary~\ref{cor:closure}).
\item Each lower interval satisfies
      \([0,x]_L\cong[0,c_L(x)]_L\) and is itself a range lattice
      of a corner algebra (Proposition~\ref{prop:interval}).
\item The lattice center is a von Neumann admissible complete
      Boolean algebra (Propositions~\ref{prop:center}
      and~\ref{prop:boolean_admissibility}).
\item A complemented, complete, or finite-height realization has
      the finite-product form (Theorem~\ref{thm:complete} and
      Corollary~\ref{cor:finite_recognition}).
      Every other realization has cardinality at least
      \(2^{\aleph_0}\) (Proposition~\ref{prop:cardinality}).
\item If \(L\) is distributive, it satisfies the abelian
      recognition criterion (Theorem~\ref{thm:abelian_recognition}).
\end{enumerate}
These restrictions are not asserted to be sufficient as a list.
For a realization by a type~\(\mathrm{II}_1\) factor,
Proposition~\ref{prop:ii1_two_closed} gives the additional
intrinsic requirement that every \(x\in L\) have the form
\(x=p\vee q\), with \(p,q\in\Comp(L)\) and
\(p\wedge q=0\). More generally, Nordgren's theorem determines
exactly when all elements must be finite lattice expressions
in complemented ones.
The projection lattice of an infinite-dimensional finite factor,
for example, is already complete, complemented, and modular;
Example~\ref{ex:complete_obstructions} explains why it cannot be a
full affiliated-subspace lattice. Identifying a possible projection
lattice is only one part of the general realization problem.

\subsection{Positive-cone coordinatization}

The positive-cone model gives an exact criterion without a chosen
Hilbert space. Its auxiliary data are an abstract operator algebra
and its Banach-space duality.

\begin{theorem}[Analytic coordinatization]\label{thm:analytic}
A lattice \(L\) is isomorphic to \(\Aff(\mathscr{M})\) for a nonzero
von Neumann algebra \(\mathscr{M}\) if and only if there exist:
\begin{enumerate}[label=(\roman*),leftmargin=*]
\item a nonzero unital complex \(C^*\)-algebra \(\mathscr{A}\)
      which, with its \(C^*\)-norm, is isometrically a dual Banach space;
\item a surjection \(\lambda:\mathscr{A}_+\to L\) such that
      \[
       \lambda(a)\leq\lambda(b)
       \quad\Longleftrightarrow\quad
       a\leq\kappa b\text{ for some }\kappa>0.
      \]
\end{enumerate}
\end{theorem}
\begin{proof}
For a realization take \(\mathscr{A}=\mathscr{M}\) and
\(\lambda(a)=\ran a^{1/2}\), using Proposition~\ref{prop:cone}.
Conversely, Sakai's characterization \cite[\S1, main theorem]{Sakai}
realizes \(\mathscr{A}\) faithfully and normally as a von Neumann
algebra. Condition (ii) identifies the fibers of \(\lambda\)
with mutual scalar-domination classes and their quotient order
with \(L\). Proposition~\ref{prop:cone} completes the proof.
\end{proof}

The duality in (i) is isometric for the given \(C^*\)-norm.
The theorem is a necessary-and-sufficient analytic criterion; it
does not replace the existence of \(\mathscr{A}\) and its predual
by conditions on the lattice operations. The next construction
identifies the additional comparison data more explicitly.

\subsection{Increasing projection sequences and normal states}

For a von Neumann algebra \(\mathscr{M}\), let
\(\operatorname{St}_{\mathrm{n}}(\mathscr{M})\) denote its normal
states: the ultraweakly continuous positive complex-linear
functionals \(\varphi\) with \(\varphi(1)=1\).
They determine the positive order. Indeed, in a faithful normal
representation the vector states
\(a\mapsto\langle a\xi,\xi\rangle\), \(\|\xi\|=1\), are normal,
and nonnegativity of all these values is precisely positivity
\cite[I.2.6.7 and III.2.1.4]{Blackadar}.

For any partially ordered set \(C\), write
\[
 \Inc(C)=\{(x_n)_{n\geq0}:x_n\in C,\ x_n\leq x_{n+1}\}.
\]
For \(\mathbf{p}=(p_n)\in\Inc(\mathscr{M}_{\mathrm{proj}})\),
define the norm-convergent series
\begin{equation}\label{eq:general_sequence_generators}
 a_{\mathbf{p}}=\sum_{n\geq0}2^{-n-1}p_n,
 \qquad
 b_{\mathbf{p}}=\sum_{n\geq0}3\cdot4^{-n-1}p_n.
\end{equation}
Set
\[
 \mathbf{p}\preccurlyeq_{\mathscr{M}}\mathbf{q}
 \quad\Longleftrightarrow\quad
 b_{\mathbf{p}}\leq\kappa b_{\mathbf{q}}
       \text{ for some }\kappa>0,
\]
and let \(\mathbf{p}\sim_{\mathscr{M}}\mathbf{q}\) denote mutual
comparison. This is a preorder, and its quotient
\[
 \mathfrak{Q}(\mathscr{M})=
 \Inc(\mathscr{M}_{\mathrm{proj}})/{\sim_{\mathscr{M}}}
\]
is initially regarded as an ordered set.

\begin{theorem}[General spectral-sequence representation]
\label{thm:general_sequences}
The map
\[
 \mathfrak{Q}(\mathscr{M})\longrightarrow\Aff(\mathscr{M}),
 \qquad [\mathbf{p}]\longmapsto\ran a_{\mathbf{p}},
\]
is an order isomorphism, and hence makes
\(\mathfrak{Q}(\mathscr{M})\) a lattice. A constant sequence with
value \(p\) corresponds to \(p\mathcal{H}\).
Moreover,
\begin{equation}\label{eq:normal_state_comparison}
\begin{split}
 \mathbf{p}\preccurlyeq_{\mathscr{M}}\mathbf{q}
 \quad\Longleftrightarrow\quad
 &\exists\kappa>0\ \forall\varphi\in
         \operatorname{St}_{\mathrm{n}}(\mathscr{M}),\\
 &\sum_{n\geq0}4^{-n}\varphi(p_n)
       \leq\kappa\sum_{n\geq0}4^{-n}\varphi(q_n).
\end{split}
\end{equation}
\end{theorem}
\begin{proof}
Put \(e_0=p_0\) and \(e_n=p_n-p_{n-1}\) for \(n\geq1\).
These are mutually orthogonal projections. Summation of the
geometric tails in \eqref{eq:general_sequence_generators} gives
\[
 a_{\mathbf{p}}=\sum_{n\geq0}2^{-n}e_n,
 \qquad
 b_{\mathbf{p}}=\sum_{n\geq0}4^{-n}e_n=a_{\mathbf{p}}^2.
\]
Consequently Douglas factorization gives
\[
 \ran a_{\mathbf{p}}\subseteq\ran a_{\mathbf{q}}
 \quad\Longleftrightarrow\quad
 b_{\mathbf{p}}\leq\kappa b_{\mathbf{q}}
       \text{ for some }\kappa>0.
\]
This proves that the map on quotient classes is well defined,
injective, and preserves and reflects order.

For surjectivity, choose a positive contraction \(a\) generating
the desired range and set \(p_n=1_{[2^{-n},\infty)}(a)\).
Scalar functional calculus gives
\[
 \tfrac12a\leq a_{\mathbf{p}}\leq a.
\]
Here \(a\) and \(a_{\mathbf{p}}\) commute, so
\(a^2/4\leq a_{\mathbf{p}}^2\leq a^2\). Douglas gives
\(\ran a_{\mathbf{p}}=\ran a\).
A constant sequence yields \(a_{\mathbf{p}}=p\).
Finally, normal states determine positive order, and their
evaluation on the norm-convergent series for
\(b_{\mathbf{p}}\) gives \eqref{eq:normal_state_comparison}
after cancellation of the common factor \(3/4\).
\end{proof}

The constant in \eqref{eq:normal_state_comparison} must work for
\emph{every} normal state. A merely faithful positive functional
does not suffice: in a finite factor a faithful trace is positive
on any two nonzero projections, although their ranges may be
incomparable. The full state comparison retains operator order.

Let \(p=\bigvee_np_n\) in the projection lattice. The spectral
description in the proof yields
\[
 c_{\mathfrak{Q}}([\mathbf{p}])=[(p,p,\ldots)],
 \qquad
 [\mathbf{p}]\in\Comp(\mathfrak{Q}(\mathscr{M}))
 \Longleftrightarrow p_k=p\text{ for some }k.
\]
For the second assertion, closedness of the range is equivalent
to \(a_{\mathbf{p}}\) being bounded below on \(p\mathcal{H}\),
and its dyadic spectral values show that this is equivalent to
eventual constancy of the sequence. In the abelian case the
comparison reduces to uniform shifts, recovering
\(\mathfrak{S}(\mathscr{M}_{\mathrm{proj}})\).

In general the lattice operations on \(\mathfrak{Q}(\mathscr{M})\)
are not given by pointwise projection joins and meets. Already
for constant sequences, the constant \(p\vee q\) represents
\(\overline{p\mathcal{H}+q\mathcal{H}}\), whereas the full-lattice
join represents \(p\mathcal{H}+q\mathcal{H}\), which can be
nonclosed. The graph example in Section~\ref{sec:closure} exhibits
this difference. Nor is a sequence class asserted to be the
supremum of its constant spectral cuts.

\subsection{An exact criterion using the complemented elements}

The coefficient algebra in a realization is already determined
up to Jordan isomorphism by the complemented elements. The
following theorem separates this reconstruction step from the
additional comparison of nonclosed ranges.

\begin{theorem}[Coordinatization by projection sequences]
\label{thm:core_sequence_recognition}
Let \(L\) be a nontrivial bounded lattice and put
\(C=\Comp(L)\), with its inherited order. Then \(L\) is realizable
if and only if there exist a nonzero von Neumann algebra
\(\mathscr{N}\), an order isomorphism
\(\theta:C\to\mathscr{N}_{\mathrm{proj}}\), and a surjection
\(\Lambda:\Inc(C)\to L\) such that
\[
 \Lambda((x,x,\ldots))=x\qquad(x\in C)
\]
and, for \(\mathbf{x},\mathbf{y}\in\Inc(C)\),
\begin{equation}\label{eq:core_sequence_criterion}
\begin{split}
 \Lambda(\mathbf{x})\leq\Lambda(\mathbf{y})
 \quad\Longleftrightarrow\quad
 &\exists\kappa>0\ \forall\varphi\in
        \operatorname{St}_{\mathrm{n}}(\mathscr{N}),\\
 &\sum_{n\geq0}4^{-n}\varphi(\theta(x_n))
   \leq\kappa\sum_{n\geq0}4^{-n}\varphi(\theta(y_n)).
\end{split}
\end{equation}
\end{theorem}
\begin{proof}
Suppose \(F:L\to\Aff(\mathscr{M})\) is an isomorphism. For
\(x\in C\), let \(\theta(x)\) be the unique projection with
\(F(x)=\theta(x)\mathcal{H}\). Theorem~\ref{thm:complemented}
makes \(\theta\) an order isomorphism onto
\(\mathscr{M}_{\mathrm{proj}}\). Define
\[
 \Lambda(\mathbf{x})=
 F^{-1}\!\left(\ran\sum_{n\geq0}2^{-n-1}\theta(x_n)\right).
\]
Theorem~\ref{thm:general_sequences} supplies surjectivity,
normalization on constants, and
\eqref{eq:core_sequence_criterion}.

Conversely, choose a faithful normal representation of
\(\mathscr{N}\). For \(x\in L\), choose \(\mathbf{x}\) with
\(\Lambda(\mathbf{x})=x\) and set
\[
 F(x)=\ran\sum_{n\geq0}2^{-n-1}\theta(x_n).
\]
If another sequence has the same \(\Lambda\)-value, comparison
holds in both directions in \eqref{eq:core_sequence_criterion}.
Theorem~\ref{thm:general_sequences} therefore gives equality of
the corresponding ranges. Thus \(F\) is well defined. The same
comparison shows that it preserves and reflects order, and the
surjectivity assertion of that theorem shows that it is onto
\(\Aff(\mathscr{N})\). Hence \(F\) is a lattice isomorphism.
\end{proof}

\begin{corollary}[Fixing the possible coefficient algebra]
\label{cor:fixed_coefficient}
Let \(L\) be a nontrivial bounded lattice. Suppose \(\Comp(L)\) is order-isomorphic to
\(\mathscr{N}_{\mathrm{proj}}\) for a fixed nonzero von Neumann
algebra \(\mathscr{N}\). Then
\[
 L\text{ is realizable}
 \quad\Longleftrightarrow\quad
 L\cong\mathfrak{Q}(\mathscr{N})
 \quad\Longleftrightarrow\quad
 L\cong\mathfrak{D}(\mathscr{N}).
\]
\end{corollary}
\begin{proof}
If \(L\cong\Aff(\mathscr{M})\), its complemented elements give
\(\mathscr{M}_{\mathrm{proj}}\cong\mathscr{N}_{\mathrm{proj}}\).
Proposition~\ref{prop:projectionrigidity} makes the algebras
Jordan \(*\)-isomorphic, and Proposition~\ref{prop:jordan}
gives \(L\cong\Aff(\mathscr{N})\). The two representation models
give the asserted equivalences. The reverse implication follows
directly from either model.
\end{proof}

The theorem quantifies \(\theta\) and \(\Lambda\) together.
It does not assert that an arbitrarily prescribed isomorphism
of the complemented elements extends to the full lattice.
The corollary permits a fixed coefficient algebra within the
determined Jordan isomorphism class; it does not fix such a
prescribed map.

These are complete necessary-and-sufficient coordinatization
criteria. They leave two analytic tasks explicit: recognizing a
von Neumann projection order and supplying the normal-state
comparison on its increasing sequences. Consequently they do
not constitute an unrestricted intrinsic characterization by
order data alone. The simpler intrinsic description in the
distributive case is possible because commutativity replaces
that comparison by uniform shifts of Boolean sequences.

\subsection{Orthogonal range models and nonabelian examples}

The sequence construction has an equivalent orthogonal form,
which is the relative version of the classical dyadic description
\cite[Theorem~1.1]{FW}. Given a positive contraction
\(a\in\mathscr{M}\), put
\[
 p_n=1_{(2^{-n-1},\,2^{-n}]}(a),\qquad
 d=\sum_{n\geq0}2^{-n}p_n,\qquad
 p=\bigvee_{n\geq0}p_n.
\]
Then \(\tfrac12d\leq a\leq d\), and commutativity of \(a,d\)
and Douglas factorization give
\begin{equation}\label{eq:weighted_range}
 \ran a=\ran d
 =\left\{\xi\in p\mathcal{H}:
        \sum_{n\geq0}4^n\|p_n\xi\|^2<\infty\right\}.
\end{equation}
Indeed, a preimage of \(\xi\) under \(d\) in \(p\mathcal{H}\)
must have components \(2^np_n\xi\), and such a preimage belongs
to the Hilbert space exactly when the displayed series is finite.
Conversely, every orthogonal sequence \((p_n)\) of projections
in \(\mathscr{M}\) defines an element of \(\Aff(\mathscr{M})\)
through \eqref{eq:weighted_range}.

\begin{example}[An explicit infinite type~I model]
\label{ex:infinite_typeI}
Fix an infinite-dimensional Hilbert space \(\mathcal{H}\).
Form the collection of subspaces
\[
 \left\{\xi\in\overline{\bigoplus_{n\geq0}\mathcal{H}_n}:
        \sum_{n\geq0}4^n\|p_n\xi\|^2<\infty\right\},
\]
where \((\mathcal{H}_n)\) runs over all sequences of mutually
orthogonal closed subspaces of \(\mathcal{H}\), and \(p_n\)
is the orthogonal projection onto \(\mathcal{H}_n\).
Ordered by inclusion, this collection is exactly
\(\Aff(\mathscr{B}(\mathcal{H}))\).
It is modular and atomistic, but is neither complemented nor
complete. Its intrinsic closure does not preserve all binary
meets, since \(\mathscr{B}(\mathcal{H})\) is not finite.
\end{example}

\begin{example}[Finite factors with infinite-dimensional range geometry]
Let \(\mathscr{R}\) be a type \(\mathrm{II}_1\) factor.
The explicitly defined quotient \(\mathfrak{Q}(\mathscr{R})\)
is an atomless modular realization. It is incomplete, while its
intrinsic closure preserves binary meets. These assertions follow
from Theorems~\ref{thm:finiteness} and~\ref{thm:complete} and
Proposition~\ref{prop:atoms}. Its complemented elements form the
complete projection lattice of \(\mathscr{R}\), which itself is
nonrealizable as a full range lattice.
\end{example}

Finite products of any of these examples are realized by finite
direct sums of the corresponding algebras. The failure of the
unrestricted infinite-product formula in
Section~\ref{sec:structure} reflects precisely the uniform
comparison constant in the positive-cone and state formulations.

\section{Additional structure for associative reconstruction}
\label{sec:orientation}

The loss of associative orientation is exact and
unavoidable for the single unadorned lattice.
There are, however, concrete ways to supplement the
recovered Jordan algebra.

For self-adjoint \(a,b\), define the real bilinear bracket
\[
 \{a,b\}=\frac{ab-ba}{2i}.
\]
Together with \(a\circ b\), it determines
\[
 ab=a\circ b+i\{a,b\}.
\]
A Jordan \(*\)-isomorphism preserving this bracket
is therefore multiplicative. On an anti-isomorphic
summand the bracket changes sign.
This is the elementary manifestation of the orientation
issue studied in \cite{AlfsenShultz}.

Matrix order provides another precise sufficient condition.
A complex-linear map \(J:\mathscr{M}\to\mathscr{N}\) is
\emph{\(2\)-positive} if its entrywise amplification
\[
 J^{(2)}:\mathbb{M}_2(\mathscr{M})\longrightarrow
             \mathbb{M}_2(\mathscr{N}),\qquad
 [a_{ij}]\longmapsto[J(a_{ij})],
\]
maps positive matrices to positive matrices.

\begin{proposition}\label{prop:2positive}
A unital Jordan \(*\)-isomorphism \(J:\mathscr{M}\to \mathscr{N}\)
that is \(2\)-positive is a \(*\)-isomorphism.
\end{proposition}
\begin{proof}
Apply \(J\) entrywise to the positive block matrix
\[
 \begin{pmatrix}a^*a&a^*\\a&1\end{pmatrix}.
\]
Its Schur complement gives
\(J(a^*a)\geq J(a)^*J(a)\).
Applying the same argument to \(a^*\) gives
\(J(aa^*)\geq J(a)J(a)^*\).
Jordan preservation implies equality of the sums
of the two sides, so both nonnegative defects vanish.
Thus \(J(a^*a)=J(a)^*J(a)\) for every \(a\).
Complex polarization yields
\(J(a^*b)=J(a)^*J(b)\), and hence multiplicativity.
\end{proof}

This proposition concerns an enrichment of the reconstructed
coefficient algebra, not a property that has already been
defined in the language of one range lattice.
Similarly, if a lattice map is known in advance to be
\(\Phi_{\mathrm{aff}}^s\) for a unital normal
\(*\)-homomorphism, Proposition~\ref{prop:functor}
already gives associative reconstruction.

If the restriction of a specified range-lattice
isomorphism to the projection core also preserves
orthogonality, Dye's theorem \cite{Dye}, away from
type \(\mathrm{I}_2\) direct summands, gives a Jordan
\(*\)-isomorphism agreeing with that restriction.
Under the hypotheses of
Theorem~\ref{thm:range_map_classification}, Nordgren's generation
theorem then identifies the entire range map with \(J_s\).
For type~\(\mathrm{II}_1\) factors this is equivalently the
condition \(b=1\) in the normalized form of
Corollary~\ref{cor:ii1_orthogonality}.
The abelian power automorphisms exhibit the obstruction when
an infinite-dimensional abelian direct summand is present.

    \section*{AI Statement}
    The main ideas and strategies presented in this paper are the author’s own and originated from his PhD thesis \cite{ghosh2025thesis}. At a later stage, Gemini was used to streamline few proofs and assist in identifying relevant references. The author has independently verified all references and takes full responsibility for any remaining errors.
    
    \section*{Acknowledgements}
    
The author formulated the main question and began developing the approach
taken in this paper after completing his Ph.D. He is grateful to
Professor Kunal Krishna Mukherjee and Chinmay Tamhankar for their many discussions
on affiliated operators during his stay at IIT Madras from November 2025
to February 2026. His conversations with Professor Mukherjee helped shape
the manuscript. The idea of using scalar domination in
\S~\ref{subsec:scalar-domination} arose from a discussion with
Chinmay Tamhankar.

	\medskip
	
	\bibliographystyle{amsalpha} 
	\bibliography{references}

\end{document}